\documentclass[11pt,a4paper,reqno]{amsart}
\usepackage[T1]{fontenc}
\usepackage[utf8]{inputenc}
\usepackage{lmodern,amsmath,amssymb,mathtools}
\usepackage[expansion=false]{microtype}
\usepackage[margin=29mm,top=27mm,bottom=29mm,headheight=14pt,headsep=12pt]{geometry}
\usepackage{xcolor}
\definecolor{ink}{RGB}{17,53,86}
\usepackage[colorlinks=true,linkcolor=ink,citecolor=ink,urlcolor=ink,bookmarksnumbered=true,bookmarksdepth=3]{hyperref}
\hypersetup{pdftitle={A Liouville theorem for the Lane-Emden system on the Heisenberg group},pdfauthor={Jialin Wang, Shuijin Zhang},pdfsubject={Central truncations and localized interactions}}
\allowdisplaybreaks[2]
\newcommand{\proofstep}[1]{\par\smallskip\noindent\textit{#1.}\enspace\ignorespaces}
\numberwithin{equation}{section}
\newtheorem{theorem}{Theorem}[section]
\newtheorem{lemma}[theorem]{Lemma}
\newtheorem{proposition}[theorem]{Proposition}
\newtheorem{corollary}[theorem]{Corollary}
\theoremstyle{remark}
\newtheorem{remark}[theorem]{Remark}
\newcommand{\HH}{\mathbb H^n}
\newcommand{\RR}{\mathbb R}
\newcommand{\LH}{\Delta_{\mathbb H}}
\newcommand{\nh}{\nabla_{\!H}}
\newcommand{\divh}{\operatorname{div}_{H}}
\newcommand{\Div}{\operatorname{div}}
\newcommand{\supp}{\operatorname{supp}}
\newcommand{\dd}{\,\mathrm d}
\newcommand{\D}{\mathrm d}
\newcommand{\ip}[2]{\langle #1,#2\rangle}
\newcommand{\E}{\mathcal E}
\newcommand{\en}{\mathfrak e}
\newcommand{\reg}{\mathcal R}
\newcommand{\Tset}{\mathcal T}
\newcommand{\Z}{\mathcal Z}
\newcommand{\eps}{\varepsilon}
\newcommand{\ind}{\mathbf 1}
\newcommand{\arx}[1]{\href{https://arxiv.org/abs/#1}{arXiv:#1}}

\title[The Lane--Emden system on the Heisenberg group]{A Liouville theorem for the Lane--Emden system\\ on the Heisenberg group}
\makeatletter
\renewcommand{\@setauthors}{%
  \par\nobreak\vspace{12pt}%
  {\centering\normalfont\normalsize\authors\par}%
  \nobreak\vspace{6pt}}
\makeatother
\author[J. Wang, S. Zhang]{Jialin Wang, Shuijin Zhang\textsuperscript{*}}
\address{Department of Mathematics, Gannan Normal University, Ganzhou,
Jiangxi 341000,\newline People's Republic of China}
\email{\href{mailto:wangjialin@gnnu.edu.cn}{wangjialin@gnnu.edu.cn} (J. Wang)}
\email{\href{mailto:zhangshuijin@gnnu.edu.cn}{zhangshuijin@gnnu.edu.cn} (S. Zhang)}
\thanks{\textsuperscript{*}Corresponding author: Shuijin Zhang
(\href{mailto:zhangshuijin@gnnu.edu.cn}{\texttt{zhangshuijin@gnnu.edu.cn}}).}
\date{}
\subjclass[2020]{Primary 35R11, 35B65; Secondary 35J61, 35J75}
\keywords{Lane--Emden system, Heisenberg group, Liouville theorem, Rellich identity, central truncation, interaction measure}
\begin{document}  
\begin{abstract}
We study the system
\[
 -\LH u=v^p,\qquad -\LH v=u^q\qquad\text{in }\mathbb H^n,\quad n\ge1.
\]
Let $Q=2n+2$, $p,q>0$, $pq>1$, $\alpha=2(p+1)/(pq-1)$ and
$\beta=2(q+1)/(pq-1)$. We prove that there are no positive classical
entire solutions if
\[
 \frac1{p+1}+\frac1{q+1}>\frac{Q-2}{Q}
 \quad\text{and}\quad \max\{\alpha,\beta\}\ge Q-3 .
\]
We adapt the De Giorgi--Stampacchia truncations in Mitidieri's 2026
preprint to lines parallel to the center. We combine the test function
method with the interaction measure. A horizontal correction
to the localized dilation cancels the central commutator. Varying the
center of this dilation while keeping the cutoff fixed gives an
estimate on thin annuli. At $\max\{\alpha,\beta\}=Q-3$, two disjoint balls in each retained annulus
recover the radial length needed in the mass estimate. The result covers
the full subcritical range on $\mathbb H^1$. 
\end{abstract}
\maketitle
\markboth{J. Wang, S. Zhang}{The Lane--Emden system on the Heisenberg group}

\section{Introduction}\label{sec:intro}
We consider the Lane--Emden system
\begin{equation}\label{sys}
 \begin{cases}
  -\LH u=v^p &\text{in }\HH,\\
  -\LH v=u^q &\text{in }\HH,\\
  u,v>0 &\text{in }\HH .
 \end{cases}
\end{equation}
Here $\LH$ is the standard sub-Laplacian, $n\ge1$, and $Q=2n+2$
is the homogeneous dimension. We seek conditions on the powers alone
that exclude classical entire solutions, without imposing symmetry,
boundedness or decay at infinity. We assume $p,q>0$ and focus on $pq>1$. The elementary case
$pq\le1$ is treated after Lemma~\ref{mass}. Set
\begin{equation}\label{exps}
 \alpha=\frac{2(p+1)}{pq-1},\qquad
 \beta=\frac{2(q+1)}{pq-1}.
\end{equation}
The conjectured nonexistence range is the region below the critical
hyperbola,
\begin{equation}\label{sub}
 \frac1{p+1}+\frac1{q+1}>\frac{Q-2}{Q},
 \qquad\text{or equivalently}\qquad \alpha+\beta>Q-2 .
\end{equation}
The problem is to exploit the equality in both equations when the
usual estimates for supersolutions cease to imply a contradiction.

\subsection{The Euclidean problem}
For the Laplacian in $\RR^N$, $N\ge3$, the corresponding hyperbola
has $N$ in place of $Q$. Serrin and Zou \cite{sz98} established the
existence of positive radial solutions on and above this curve.
In the opposite direction, the Rellich identity for Hamiltonian systems
developed by Mitidieri \cite{mit93} was central to the early
nonexistence theory. In 1996, James Serrin and Henghui Zou \cite{sz96}
combined integral estimates with the Rellich--Pohozaev identity.
In particular, they proved the three-dimensional conjecture under
a polynomial growth assumption. Their argument illustrates the
difficulty that persists in higher dimensions. The coefficient of the
interior integral has the desired sign, but the boundary integrals
involve both components and their derivatives.

A parallel line of work used moving planes. De Figueiredo and Felmer
\cite{df} treated a range determined by the separate Sobolev exponents.
Busca and Man\'asevich \cite{bm} used the scaling powers of the system
to obtain a further nonexistence region. Pol\'a\v cik, Quittner and
Souplet \cite{pqs} removed the growth assumption in dimension three
by a doubling and rescaling argument. In 2009, Souplet \cite{sou} proved
the full conjecture in dimension four. For $N\ge5$, his Theorem~2
also gives nonexistence under strict subcriticality and the additional
condition $\max\{\alpha,\beta\}>N-3$. The inequality in that theorem
is strict.

In 2018, Kui Li and Zhitao Zhang \cite{lz18} obtained further estimates by
combining rescaling with Sobolev inequalities on spheres. They also
settled the weighted H\'enon--Lane--Emden conjecture in dimension
three \cite{lz19}. In 2025, Kui Li, Mingxiang Li and
Juncheng Wei \cite{llw} used an Obata-type integral inequality and
Picone's identity to cover, for $N\ge5$ and $p,q\ge1$, the region
\[
 \frac1{p+1}+\frac1{q+1}\ge 1-\frac2N+\frac4{N^2}.
\]
Lu and Zhang \cite{luz} studied a disk in the exponent plane tangent
to the critical hyperbola.

In September 2026, OpenAI \cite{oai} gave a proof of the subcritical
H\'enon--Lane--Emden conjecture. The proof represents the two
nonlinear energies as the marginals of a positive measure on pairs
of points. This permits a simultaneous variation of the two variables
of the Newtonian kernel. A one-dimensional comparison on intervals
and an average over centers then control the localized interaction.

These ideas also led to results for nonlocal equations. Linfeng Mei
and Juncheng Wei \cite{mw} proved the fractional Lane--Emden conjecture
for $0<s<1$. Li, Lu and Zhang \cite{llz} considered the fractional
H\'enon--Lane--Emden problem. For a system with Hartree interactions,
Du, Li and Minbo Yang \cite{dly} formulated the corresponding conjecture
and obtained partial results. Yuxia Guo, Niu, Tang and Wang \cite{gntw}
subsequently gave a proof using a Gaussian representation of the kernels
and a Pohozaev identity.

\subsection{The Heisenberg group}
The scalar equation provides two points of reference. Jerison and Lee
\cite{jl} obtained the critical bubbles, while Ma and Ou \cite{mo}
established the subcritical Liouville theorem for the scalar power
equation. On the critical diagonal $p=q=(Q+2)/(Q-2)$, a suitably
normalized bubble in both components solves \eqref{sys}.

For systems, Pohozaev and V\'eron \cite{pv} used test functions for
semilinear differential inequalities on $\HH$. For the unweighted pair
of inequalities their result covers $1<p,q\le Q/(Q-2)$.
The method belongs to the theory of nonlinear capacity estimates
developed in \cite{mp}. In a paper received in 2002 and published in 2004,
El Hamidi and Kirane \cite{ek} improved the estimates for systems by
coupling the two test function inequalities before eliminating the
source integrals. D'Ambrosio and Mitidieri \cite{dm} obtained related
results for quasilinear systems on Carnot groups. For the equations
themselves, Kumar, Ruzhansky and Rong Zhang \cite{krz} combined moving
planes with integral estimates for cylindrical solutions.

Our first attempt to apply the Euclidean argument of \cite{oai}
directly to \eqref{sys} encountered a difficulty with translations.
A horizontal displacement changes the central difference in the
fundamental solution by a term that depends on the other point.
The resulting kernel on a horizontal line may lack reflection
symmetry altogether. Moreover, choosing the endpoints in terms of
the opposing variable can destroy the marginal identity used to
recover the level value.

In December 2026 Mitidieri \cite{mit26} gave another proof of the
Euclidean conjecture. He incorporated the interval comparison of
\cite{oai} into a localized Rellich identity by means of
De Giorgi--Stampacchia truncations \cite{dg,st}. On $\HH$ the
central fibers furnish a family of lines on which the group phase
is a fixed translation for a given pair of horizontal coordinates.
We use these fibers to recover the nonlinear coefficients. The
horizontal variation is determined by the same scalar test function
through the contact condition. This yields a local estimate in which
the center of the dilation is free to move inside the transition region.

\subsection{Main result}
Our nonexistence criterion includes the endpoint of the following
range of scaling exponents.
\begin{theorem}\label{main}
Let $n\ge1$, $Q=2n+2$ and $p,q>0$. Assume $pq>1$ and
\eqref{sub}. If
\begin{equation}\label{range}
 \max\{\alpha,\beta\}\ge Q-3,
\end{equation}
then \eqref{sys} has no positive entire solution
$(u,v)\in C^2(\HH)\times C^2(\HH)$. Equivalently, every nonnegative
classical entire solution of the two equations is identically zero.
\end{theorem}

\subsubsection*{Comparison with earlier results}
With unit coefficients and zero weights, the condition of
\cite[Theorem~2.2]{ek} for $p,q>1$ is
\[
 Q\le 2+\frac{\max\{2+2p,2q+2\}}{pq-1}
    =2+\max\left\{\frac{2(p+1)}{pq-1},\frac{2(q+1)}{pq-1}\right\}.
\]
Subtracting two and using \eqref{exps} gives
$\max\{\alpha,\beta\}\ge Q-2$.
The same condition for positive powers with $pq>1$ follows from
\cite[Corollary~4.2, Theorem~4.6 and (4.14)]{dm}. These results
apply to differential inequalities. For solutions of the equations,
Theorem~\ref{main} covers the additional subcritical strip
$Q-3\le\max\{\alpha,\beta\}<Q-2$. The difference of one in the
threshold comes from packing balls at separated radii.

A cylindrical function has the form $u(z,t)=U(|z|,t)$.
Kumar, Ruzhansky and Zhang \cite[Corollary~1.3]{krz} exclude positive
cylindrical weak solutions in $H^1_{\rm loc}\cap C^0$ for
$0<p,q<(Q+2)/(Q-2)$. For classical solutions our result removes
the symmetry requirement under \eqref{sub} and \eqref{range}. The two exponent
regions are not nested in general. Indeed, on $\mathbb H^2$ one has $Q=6$, $Q-3=3$ and
$(Q+2)/(Q-2)=2$. Take $(p,q)=(5/2,4/3)$. Then $pq-1=7/3$ and
\[
 \alpha=\frac{2(7/2)}{7/3}=3,\qquad
 \beta=\frac{2(7/3)}{7/3}=2,\qquad \alpha+\beta=5>4.
\]
This pair is on the endpoint of \eqref{range} and outside the square
$p,q<2$. Conversely $p=q=9/5$ lies inside that square. On the
diagonal $p=q>1$ we have
$\alpha=\beta=2(p+1)/[(p-1)(p+1)]=2/(p-1)$, so in this example
$\alpha=\beta=5/2<3$.

\begin{corollary}\label{h1}
On $\mathbb H^1$, there is no positive classical entire solution of
\eqref{sys} for any $p,q>0$ such that $1/(p+1)+1/(q+1)>1/2$.
\end{corollary}
\begin{proof}
\leavevmode\pdfbookmark[3]{The first Heisenberg group}{proof-h1}%
Here $Q=2\cdot1+2=4$, so $(Q-2)/Q=1/2$. Assume first $pq>1$.
Writing the hypothesis over the positive common denominator
$2(p+1)(q+1)$ gives
\[
 2(p+q+2)>(p+1)(q+1)
 \quad\Longleftrightarrow\quad p+q+2>pq-1 .
\]
It follows that
\[
 \max\{\alpha,\beta\}\ge\frac{\alpha+\beta}{2}
 =\frac{p+q+2}{pq-1}>1=Q-3.
\]
Both hypotheses of Theorem~\ref{main} hold. If $pq\le1$, the mass
inequalities in Remark~\ref{smallpq} give nonexistence without any use
of the scaling exponents. These two cases exhaust $p,q>0$.
\end{proof}

\subsection{Strategy of the proof}
After interchanging the two equations if necessary, take $p\ge q$ and put
\begin{equation}\label{pars}
 m=Q-2=2n,\qquad d=m-\alpha,\qquad \sigma=\alpha+\beta-m.
\end{equation}
Indeed, the substitution $(u,v,p,q)\mapsto(v,u,q,p)$ preserves the
system and interchanges $\alpha$ and $\beta$. With the chosen order,
$\alpha-\beta=2(p-q)/(pq-1)\ge0$, so \eqref{range} reads
$\alpha\ge m-1$, or $d\le1$. The exponent $d$ governs the mass
of $v^p$ on balls, whereas
$\sigma>0$ governs the rescaling of the nonlinear energy.
The new range is $0<d\le1$. A large energy in a ball forces high
values in each surrounding annulus. At scale $r$ this gives order
$r^{-1}$ separated balls. After a suitable normalization their masses
are bounded below by a common multiple of $r^d$. This is already
incompatible with the mass bound when $d<1$.

At $d=1$ the factors $r^{-1}$ and $r^d$ cancel in the mass estimate. We first show that the normalized
mass can be made arbitrarily small. A stopping argument then shows
that, on a nearly minimizing ball, the energy in the inner half grows
faster than any fixed inverse power of this mass. We divide the radial
interval according to the energy of the enclosed ball. If the large
values of a thin annulus lie near one point, centering a contact
dilation there forces that annulus to carry a definite fraction of
the energy of its class. There are few such annuli. In the others we
can place two disjoint balls whose radii add up to almost the full
width of the annulus. The second equation supplies a positive lower
bound for the mass on the region left over.

Section~\ref{sec:potential} develops the potential representation,
central truncations and interaction identity. Section~\ref{sec:shell}
establishes the annular estimates. Section~\ref{sec:selection}
normalizes the source mass and handles the strict range.
Sections~\ref{sec:tree} and~\ref{sec:packing} treat the two steps
of the endpoint argument. Section~\ref{sec:proof} completes the proof.

\section{Potentials, central truncations and an interaction identity}\label{sec:potential}

\subsection{Geometry and scaling}

\subsubsection*{Group law, distance and volume}
Write $\xi=(z,t)$, $\eta=(w,s)$, with $z=(x,y)\in\RR^{2n}$,
$x,y\in\RR^n$ and $t\in\RR$. The matrix $J(x,y)=(-y,x)$
satisfies $J^T=-J$, $J^2=-\mathrm{Id}$ and $J^T J=\mathrm{Id}$.
In particular $\ip{Jz}z=0$ and $|Jz|=|z|$. We use
\[
 \xi\eta=(z+w,t+s-2\ip{Jz}w),\quad
 \delta_R(z,t)=(Rz,R^2t),\quad \rho(z,t)=(|z|^4+t^2)^{1/4}.
\]
Lebesgue integration in all $m+1$ coordinates is understood unless a
measure or a variable of integration is specified. We recall the
geometric facts used below with this choice of central coordinate.
See \cite{blu} for the general theory.

The identity is $0=(0,0)$. Since $\ip{Jw}w=0$, the inverse of
$\eta$ is $(-w,-s)$, and hence
\[
 \eta^{-1}\xi=(z-w,t-s+2\ip{Jw}z),\qquad
 r(\xi,\eta)=\rho(\eta^{-1}\xi).
\]
The equalities $\rho(\xi^{-1})=\rho(\xi)$ and
$(c\eta)^{-1}(c\xi)=\eta^{-1}\xi$ give symmetry and left invariance
of $r$. To prove the triangle inequality, first suppose $z\ne0$.
The two vectors $z/|z|$ and $Jz/|z|$ are orthonormal. The squared
length of the projection of $w$ on their span is at most $|w|^2$.
Multiplication by $|z|^2$ gives
\[
 \ip zw^2+\ip{Jz}w^2\le |z|^2|w|^2 .
\]
This is also true for $z=0$. In $\RR^2$ write
\[
 (|z+w|^2,t+s-2\ip{Jz}w)
 =(|z|^2,t)+(|w|^2,s)+2(\ip zw,-\ip{Jz}w).
\]
The Euclidean triangle inequality and $|z|\le\rho(\xi)$ give
\begin{align*}
 \rho(\xi\eta)^2
 &\le \rho(\xi)^2+\rho(\eta)^2
      +2\big(\ip zw^2+\ip{Jz}w^2\big)^{1/2}\\
 &\le \rho(\xi)^2+\rho(\eta)^2+2\rho(\xi)\rho(\eta)
   =(\rho(\xi)+\rho(\eta))^2 .
\end{align*}
Take square roots and apply the result to
$\eta^{-1}\xi=(\eta^{-1}c)(c^{-1}\xi)$. We obtain
\[
 r(\xi,\eta)\le r(\xi,c)+r(c,\eta),\qquad
 |\rho(\xi)-\rho(\eta)|\le r(\xi,\eta).
\]
The second inequality follows by using the first twice with one
point equal to the origin. Also $r(\xi,\eta)=0$ implies
$\eta^{-1}\xi=0$, hence $\xi=\eta$.

Since $\ip{J(Rz)}{Rw}=R^2\ip{Jz}w$, the dilations are automorphisms.
The definition gives $\rho(\delta_R\xi)^4=R^4\rho(\xi)^4$. Thus
for $R>0$ the map $\Phi_{c,R}(\xi)=c\delta_R\xi$ satisfies
\[
 r(\Phi_{c,R}\xi,\Phi_{c,R}\eta)
 =\rho(\delta_R(\eta^{-1}\xi))=Rr(\xi,\eta).
\]
Write $B_r(y)=\{\xi:r(\xi,y)<r\}$ and $B_r=B_r(0)$.
The inverse of $\Phi_{c,R}$ sends $\xi$ to $\delta_{1/R}(c^{-1}\xi)$,
so the distance formula gives equality of sets
\[
 \Phi_{c,R}(B_r(y))=B_{Rr}(\Phi_{c,R}y).
\]
Left translation has a triangular derivative with unit diagonal.
The derivative of $\delta_R$ has $m$ diagonal entries $R$ and one
entry $R^2$. Therefore $\det D\Phi_{c,R}=R^{m+2}=R^Q$,
Lebesgue measure is left Haar measure, and $|B_R(c)|=R^Q|B_1|$.
Every closed ball is compact, since $\rho(\xi)\le R$ implies
$|z|\le R$ and $|t|\le R^2$. Every sphere has measure zero, since
for $0<h<R$ its measure is bounded by
$|B_1|[(R+h)^Q-(R-h)^Q]$, which tends to zero with $h$.
In particular the pushforward of Haar measure by the distance to
any fixed point $c$ has density $Q|B_1|s^{Q-1}$ on $s>0$. This follows
first for intervals by subtracting ball volumes, then for nonnegative
measurable functions by approximation. Thus
\[
 \int_{\HH} L(r(\xi,c))\dd\xi
 =Q|B_1|\int_0^\infty L(s)s^{Q-1}\dd s
 \qquad (L\ge0).
\]

\subsubsection*{Horizontal fields and paths}
For the $i$th coordinate vector $e_i$ of $\RR^m$, differentiation
along $\xi(\tau e_i,0)=(z+\tau e_i,t-2\tau(Jz)_i)$ gives
\[
 T=\partial_t,\qquad Z_i=\partial_{z_i}-2(Jz)_iT,\qquad
 \nh=(Z_1,\ldots,Z_m),\qquad \LH=\sum_{i=1}^m Z_i^2 .
\]
In particular $Z_j=\partial_{x_j}+2y_jT$ and
$Z_{n+j}=\partial_{y_j}-2x_jT$ for $1\le j\le n$.
Each $Z_i$ has Euclidean divergence zero because the coefficient of
$T$ is independent of $t$ and the horizontal coefficients are constant.
Also $[Z_i,T]=0$. To calculate $[Z_i,Z_j]$, apply both products
to a smooth function $F$. In the expansion
\[
 Z_i Z_jF
 =\partial_{z_i z_j}F-2J_{ji}TF
 -2(Jz)_j\partial_{z_i}TF-2(Jz)_i\partial_{z_j}TF
 +4(Jz)_i(Jz)_jT^2F
\]
the sum of all terms except the second is symmetric in $i,j$. Thus
$[Z_i,Z_j]=2(J_{ij}-J_{ji})T=4J_{ij}T$.
In particular $[Z_j,Z_{n+j}]=-4T$. The fields and their brackets
span the full tangent space at every point.

A piecewise smooth curve $\Gamma(\tau)=(z(\tau),t(\tau))$ is
horizontal if $\dot\Gamma=\sum_i\dot z_i Z_i$, equivalently
$\dot t=-2\ip{Jz}{\dot z}$. Its horizontal length is
$\int|\dot z|\dd\tau$. For a smooth function $F$ the chain rule gives
\[
 \frac{\D}{\D\tau}F(\Gamma(\tau))
 =\sum_i\dot z_i\,Z_iF(\Gamma(\tau)).
\]
In particular its oscillation along $\Gamma$ is bounded by the
length times $\sup_\Gamma|\nh F|$.

To join $0$ to $(z,t)$, follow $(\tau z,0)$ for $0\le\tau\le1$.
This segment is horizontal since $\ip{Jz}z=0$. Starting at $z$,
traverse a square of side $a$ in a single $(x_j,y_j)$-plane and
lift it using the equation for $\dot t$. For positive orientation
the increment in the central coordinate is
\[
 -2\oint(x_j\dd y_j-y_j\dd x_j)=-2(a^2+a^2)=-4a^2.
\]
The first integral $\oint x_j\dd y_j$ is the difference of the
two vertical edge contributions, and $\oint y_j\dd x_j=-a^2$ by
the two horizontal edges. Reversing orientation changes the sign.
With $a=\sqrt{|t|}/2$ and the appropriate orientation the increment
is precisely $t$. For $t=0$ the square is unnecessary. The total
length is at most $|z|+2\sqrt{|t|}\le3\rho(z,t)$.
Left translation preserves the horizontal fields, as is seen from
$c(\xi(\tau e_i,0))=(c\xi)(\tau e_i,0)$. Translating the construction
for $\eta^{-1}\xi$ by $\eta$ therefore joins $\eta$ to $\xi$ with
length at most $C_*r(\xi,\eta)$, where $C_*=3$.

\subsubsection*{Scaling of the system and of its integrals}
For a positive solution of \eqref{sys} put
\begin{equation}\label{notation}
 f=u^q,\qquad g=v^p,\qquad
 \en=u^{q+1}+v^{p+1},\qquad \E(D)=\int_D\en,\qquad
 M=u^{1/\alpha}+v^{1/\beta}.
\end{equation}
To determine the exponents, start with arbitrary scaling powers
$A,B$ for $u,v$, respectively. For any $F$ the group law gives
\begin{align*}
 Z_i(F\circ\Phi_{c,R})(\xi)
 &=\left.\frac{\D}{\D\tau}
   F\big(c\delta_R(\xi(\tau e_i,0))\big)\right|_{\tau=0}\\
 &=\left.\frac{\D}{\D\tau}
   F\big((c\delta_R\xi)(R\tau e_i,0)\big)\right|_{\tau=0}
 =R(Z_iF)(\Phi_{c,R}\xi).
\end{align*}
Apply this identity to $Z_iF$ and sum to obtain
$\LH(F\circ\Phi_{c,R})=R^2(\LH F)\circ\Phi_{c,R}$.
Thus $u_{c,R}=R^A u\circ\Phi_{c,R}$ and $v_{c,R}=R^B v\circ\Phi_{c,R}$
satisfy
\begin{align*}
 -\LH u_{c,R}&=R^{A+2}v^p\circ\Phi_{c,R}
               =R^{A+2-pB}v_{c,R}^p,\\
 -\LH v_{c,R}&=R^{B+2}u^q\circ\Phi_{c,R}
               =R^{B+2-qA}u_{c,R}^q .
\end{align*}
Both factors equal one for every $R>0$ if and only if
$A+2=pB$ and $B+2=qA$. Substituting $B=qA-2$ in the first
gives $(pq-1)A=2(p+1)$. Substituting $A=pB-2$ in the second gives
$(pq-1)B=2(q+1)$. Because $pq>1$, the unique pair is
$(A,B)=(\alpha,\beta)$ from \eqref{exps}, which we use henceforth.
Moreover $\alpha(q+1)=\alpha+\beta+2=\beta(p+1)$ and
$\alpha+\beta+2=m+\sigma+2=Q+\sigma$. We have proved
\begin{equation}\label{powers}
 p\beta=\alpha+2,\qquad q\alpha=\beta+2,\qquad
 \alpha(q+1)=\beta(p+1)=Q+\sigma .
\end{equation}
Dividing by $Q+\sigma>0$ gives
\begin{align*}
 \frac1{p+1}+\frac1{q+1}-\frac{Q-2}{Q}
 &=\frac{\alpha+\beta}{Q+\sigma}-\frac{m}{Q}
   =\frac{Q(m+\sigma)-m(Q+\sigma)}{Q(Q+\sigma)}\\
 &=\frac{(Q-m)\sigma}{Q(Q+\sigma)}
   =\frac{2\sigma}{Q(Q+\sigma)}.
\end{align*}
This proves the equivalence in \eqref{sub}. In particular $\sigma>0$
in every later application to subcritical exponents.

From the definitions and \eqref{powers} one has
\begin{align*}
 M_{c,R}
   &=R^{\alpha/\alpha}u^{1/\alpha}\circ\Phi_{c,R}
     +R^{\beta/\beta}v^{1/\beta}\circ\Phi_{c,R}=R M\circ\Phi_{c,R},\\
 g_{c,R}&=R^{p\beta}g\circ\Phi_{c,R}=R^{\alpha+2}g\circ\Phi_{c,R},\\
 f_{c,R}&=R^{q\alpha}f\circ\Phi_{c,R}=R^{\beta+2}f\circ\Phi_{c,R},\\
 \en_{c,R}&=R^{\alpha(q+1)}u^{q+1}\circ\Phi_{c,R}
              +R^{\beta(p+1)}v^{p+1}\circ\Phi_{c,R}
           =R^{Q+\sigma}\en\circ\Phi_{c,R}.
\end{align*}
For any nonnegative $V$ the substitution $\eta=\Phi_{c,R}\xi$
gives $\int_D V(\Phi_{c,R}\xi)\dd\xi=R^{-Q}\int_{c\delta_R D}V$.
The powers that remain upon integration are
$\alpha+2-Q=-d$, $\beta+2-Q=\beta-m$ and $Q+\sigma-Q=\sigma$.
Consequently $\int_D f_{c,R}=R^{\beta-m}\int_{c\delta_R D} f$, and
\begin{equation}\label{scaling}
 M_{c,R}(\xi)=R M(c\delta_R\xi),\quad
 \int_D g_{c,R}=R^{-d}\int_{c\delta_R D} g,\quad
 \E_{c,R}(D)=R^\sigma\E(c\delta_R D).
\end{equation}
We shall also use the pointwise estimate
\[
 \en=(u^{1/\alpha})^{Q+\sigma}+(v^{1/\beta})^{Q+\sigma}
       \le 2M^{Q+\sigma}.
\]
Each summand is bounded by $M^{Q+\sigma}$ since both components are
nonnegative. Unless explicitly stated otherwise, constants $C,c>0$
may vary between inequalities and depend only on $n,p,q$ and the
fixed test functions. They are independent of the solution and of
its translation and scale. A center denoted by $c$ will always be a
point in the group.

\subsection{Source masses and potential representation}
We use the fundamental solution of Folland \cite{fol} in the normalization
corresponding to our vector fields. For a nonnegative density $h$ write
\[
 K(\xi,\eta)=c_n r(\xi,\eta)^{-m},\qquad
 Kh(\xi)=\int_{\HH}K(\xi,\eta)h(\eta)\dd\eta .
\]
The integral is initially allowed to take the value $+\infty$.
We will obtain its finiteness from the equations.

\begin{lemma}\label{mass}
For every ball $B_R(c)$ one has
\begin{equation}\label{caps}
 \int_{B_R(c)}g\le CR^{m-\alpha},\qquad
 \int_{B_R(c)}f\le CR^{m-\beta}.
\end{equation}
The system has no positive solution if $d\le0$. If $d>0$, then
\begin{equation}\label{pot}
 u=Kg,\qquad v=Kf
\end{equation}
and for every pole $\xi$,
\begin{equation}\label{tails}
 \int_{r(\xi,\eta)>R} K(\xi,\eta)g(\eta)\dd\eta\le CR^{-\alpha},
 \qquad
 \int_{r(\xi,\eta)>R} K(\xi,\eta)f(\eta)\dd\eta\le CR^{-\beta}.
\end{equation}
\end{lemma}

\begin{proof}
\leavevmode\pdfbookmark[3]{Green formula, source bounds and potentials}{proof-mass}%
\emph{Step 1. Radial differentiation.}
Set $S=|z|^4+t^2$ and work away from the identity. The identities
$Z_i t=-2(Jz)_i$ and $Z_i(Jz)_i=J_{ii}=0$ give
\begin{align*}
 Z_i S &=4|z|^2z_i-4t(Jz)_i,\\
 Z_i^2 S&=8z_i^2+4|z|^2+8(Jz)_i^2 .
\end{align*}
Since $\ip{z}{Jz}=0$ and $|Jz|=|z|$, it follows that
\begin{align*}
 |\nh S|^2
 &=16\big(|z|^6-2t|z|^2\ip{z}{Jz}+t^2|Jz|^2\big)
   =16S|z|^2,\\
 \LH S&=8|z|^2+4m|z|^2+8|Jz|^2=4(m+4)|z|^2 .
\end{align*}
Applying the chain rule to $\rho=S^{1/4}$, we obtain
\begin{align*}
 |\nh\rho|^2
 &=\tfrac1{16}S^{-3/2}|\nh S|^2
   =\frac{|z|^2}{\rho^2}\le1,\\
 \LH\rho
 &=\tfrac14 S^{-3/4}\LH S-\tfrac3{16}S^{-7/4}|\nh S|^2\\
 &=(m+4-3)\frac{|z|^2}{\rho^3}
   =\frac{Q-1}{\rho}|\nh\rho|^2 .
\end{align*}
In particular, for any real exponent $\ell$,
\[
 \LH(\rho^\ell)
 =\ell\rho^{\ell-1}\LH\rho+
   \ell(\ell-1)\rho^{\ell-2}|\nh\rho|^2
 =\ell(\ell+Q-2)\rho^{\ell-2}|\nh\rho|^2.
\]
The coefficient vanishes at $\ell=-m$. For a pole $\xi$ put
$\rho_\xi(\eta)=\rho(\xi^{-1}\eta)=r(\xi,\eta)$, using
$\rho(\zeta^{-1})=\rho(\zeta)$. Left invariance transfers all the
preceding differentiation formulas to $\rho_\xi$, with $z$ replaced
by the horizontal coordinate of $\xi^{-1}\eta$.

\proofstep{Step 2. Surface measure and normalization of the flux}
Let $\nabla_{\!E}$ denote the Euclidean gradient in $\eta$ and set
\[
 \Sigma_s(\xi)=\{\eta:\rho_\xi(\eta)=s\},\qquad
 \dd\sigma_{\xi,s}=\frac{\dd S_E}{|\nabla_{\!E}\rho_\xi|},
\]
where $\D S_E$ is Euclidean surface measure. The Euclidean gradient of
$S$ is $(4|z|^2 z,2t)$, nonzero off the origin. Left translation is a
smooth diffeomorphism, so the denominator is positive on every
$\Sigma_s(\xi)$ for $s>0$, even where $\nh\rho_\xi=0$.

Set $a_0\equiv1$ and $a_j=|\nh\rho|^j$ for $j=1,2$ away from the
origin, with $a_1(0)=a_2(0)=0$. For $j=0$ we interpret the weight
$|\nh\rho_\xi|^0$ as one, including at characteristic points.
Each $a_j$ is homogeneous of degree zero. Since $\rho(0,t)=|t|^{1/2}$,
the gauge fails to be locally Lipschitz in the Euclidean metric at
the pole. Fix $0<b<s$ and first work on the annulus
\[
 \Omega_{b,s}(\xi)=\{\eta:b<\rho_\xi(\eta)<s\}.
\]
The function $\rho_\xi$ is smooth on a neighborhood of the closed
annulus, where $|\nabla_{\!E}\rho_\xi|>0$. The Euclidean coarea
formula and left invariance give, for $j=0,1,2$,
\begin{align*}
 \int_b^s\!\int_{\Sigma_\tau(\xi)}
   \frac{|\nh\rho_\xi|^j}{|\nabla_{\!E}\rho_\xi|}\dd S_E\dd\tau
 &=\int_{\Omega_{b,s}(\xi)}|\nh\rho_\xi|^j\dd\eta\\
 &=\int_{B_s(\xi)}a_j(\xi^{-1}\eta)\dd\eta
   -\int_{B_b(\xi)}a_j(\xi^{-1}\eta)\dd\eta\\
 &=(s^Q-b^Q)\int_{B_1}a_j(\zeta)\dd\zeta .
\end{align*}
In the last line we used $\eta=\xi\delta_R\zeta$ separately for
$R=s$ and $R=b$. The Jacobian is $R^Q$ and
$a_j(\delta_R\zeta)=a_j(\zeta)$. Since the integrand is nonnegative,
monotone convergence as $b\downarrow0$ yields
\[
 \int_0^s\!\int_{\Sigma_\tau(\xi)}
       |\nh\rho_\xi|^j\dd\sigma_{\xi,\tau}\dd\tau
 =s^Q\int_{B_1}a_j(\zeta)\dd\zeta .
\]
The inner integral is continuous for $\tau>0$. Indeed, the map
$\zeta\mapsto\xi\delta_\tau\zeta$ parametrizes $\Sigma_\tau(\xi)$
by the fixed compact surface $\Sigma_1(0)$. On each compact interval
of positive radii, the surface Jacobian and the pulled-back
integrand are continuous and bounded. Differentiating in $s$ thus
gives, for every $s>0$,
\[
 \int_{\Sigma_s(\xi)}|\nh\rho_\xi|^j\dd\sigma_{\xi,s}
 =s^{Q-1}A_j,\qquad
 A_j=Q\int_{B_1}a_j(\zeta)\dd\zeta .
\]
Here $A_0=Q|B_1|$ and $0<A_2\le A_0$. We take $c_n=(mA_2)^{-1}$.
Since $m+1=Q-1$, the normalization reads
\[
 c_nm s^{-m-1}\int_{\Sigma_s(\xi)}
        |\nh\rho_\xi|^2\dd\sigma_{\xi,s}=1 .
\]
In particular this weighted surface integral, including its prefactor,
defines a probability measure on each sphere.

\proofstep{Step 3. Green's formula with both boundary terms}
Let $W(\eta)=c_n(\rho_\xi(\eta)^{-m}-R^{-m})$ and
$\Omega_a=\{a<\rho_\xi<R\}$ for $0<a<R$. By Step 1,
$\LH W=0$ in $\Omega_a$ and
$\nh W=-c_nm\rho_\xi^{-m-1}\nh\rho_\xi$. For a $C^2$ function $U$
write $F=-\LH U$. The product rule gives
\[
 \sum_i Z_i(U Z_i W-W Z_i U)
 = U\LH W-W\LH U=WF.
\]
Regard $Z_i$ as a Euclidean vector field with zero divergence.
On the outer boundary of $\Omega_a$ its component along the outward
unit normal is $Z_i\rho_\xi/|\nabla_{\!E}\rho_\xi|$. On the inner
boundary this expression carries the opposite sign. The divergence
theorem and $W|_{\Sigma_R(\xi)}=0$ now give
\begin{align*}
 \int_{\Omega_a} WF\dd\eta
 &=-c_nm R^{-m-1}\int_{\Sigma_R(\xi)}
           U|\nh\rho_\xi|^2\dd\sigma_{\xi,R}\\
 &\quad+c_nm a^{-m-1}\int_{\Sigma_a(\xi)}
           U|\nh\rho_\xi|^2\dd\sigma_{\xi,a}\\
 &\quad+c_n(a^{-m}-R^{-m})\int_{\Sigma_a(\xi)}
           \ip{\nh U}{\nh\rho_\xi}\dd\sigma_{\xi,a}.
\end{align*}
By the normalization in Step 2 the absolute difference between the
second term and $U(\xi)$ is bounded by
$\sup_{\Sigma_a(\xi)}|U-U(\xi)|$, which tends to zero. The absolute
value of the last term is bounded by
\[
 c_n a^{-m}\sup_{\overline B_R(\xi)}|\nh U|\, A_1 a^{Q-1}
 = c_n A_1 a\sup_{\overline B_R(\xi)}|\nh U|.
\]
For the volume integral use $0\le W\le c_n\rho_\xi^{-m}$ and
\[
 \int_{B_a(\xi)}\rho_\xi^{-m}\dd\eta
 = A_0\int_0^a s^{Q-1-m}\dd s=A_0a^2/2.
\]
The omitted integral thus tends to zero, since $F$ is locally bounded.
Let $a\downarrow0$ and move the outer boundary term to the other side.
For $U=u$ and $F=g$ this proves
\begin{align}
 u(\xi)
 &= c_n\int_{B_R(\xi)}(\rho_\xi^{-m}-R^{-m})g\dd\eta
    \notag\\
 &\quad+c_n m R^{1-Q}\int_{\rho_\xi=R}
       u\,\frac{|\nh\rho_\xi|^2}{|\nabla_{\!E}\rho_\xi|}\dd S_E .
 \label{green}
\end{align}
The same formula holds for $U=v$ and $F=f$. For a general compactly
supported smooth $U$, take $R$ large enough that $U$ vanishes near
$\Sigma_R(\xi)$. Since $\int_{\HH}\LH U=0$ by integration by parts,
the constant $-c_nR^{-m}$ disappears from the volume integral. This
proves $\int K(\xi,\eta)(-\LH U)(\eta)\dd\eta=U(\xi)$, verifying the
fundamental solution normalization.

The last term in \eqref{green} is nonnegative for a positive solution.
The functions $(\rho_\xi^{-m}-R^{-m})_+$ increase to $\rho_\xi^{-m}$
as $R\to\infty$. Monotone convergence for the volume terms gives
\[
 0<Kg(\xi)\le u(\xi),\qquad 0<Kf(\xi)\le v(\xi).
\]
This step uses neither integrability at infinity nor an assumption on
boundary decay.

\proofstep{Step 4. Source bounds by the test function method when $p,q>1$}
To see how the powers in \eqref{caps} arise in the method of \cite{ek},
fix $0\le\phi\le1$ in $C_c^\infty(B_2)$ with $\phi=1$ on $B_1$.
Let $\Phi_R(\eta)=\Phi_{c,R}^{-1}(\eta)=\delta_{1/R}(c^{-1}\eta)$ and set $\phi_R=\phi\circ\Phi_R$.
By left invariance and homogeneity,
\[
 Z_i\phi_R=R^{-1}(Z_i\phi)\circ\Phi_R,\qquad
 \LH\phi_R=R^{-2}(\LH\phi)\circ\Phi_R .
\]
Take an integer $k\ge2\max\{q/(q-1),p/(p-1)\}$. Then
\begin{align*}
 |\LH(\phi_R^k)|
 &\le k\phi_R^{k-1}|\LH\phi_R|
    + k(k-1)\phi_R^{k-2}|\nh\phi_R|^2\\
 &\le C R^{-2}\phi_R^{k-2}.
\end{align*}
Define $\widehat G_R=\int g\phi_R^k$ and $\widehat F_R=\int f\phi_R^k$.
As $k-2\ge k/q$ and $k-2\ge k/p$, H\"older's inequality gives
\begin{align*}
 \int_{B_{2R}(c)}u\phi_R^{k-2}
 &\le\int_{B_{2R}(c)}(u^q\phi_R^k)^{1/q}
 \le\widehat F_R^{1/q}|B_{2R}|^{1-1/q},\\
 \int_{B_{2R}(c)}v\phi_R^{k-2}
 &\le\int_{B_{2R}(c)}(v^p\phi_R^k)^{1/p}
 \le\widehat G_R^{1/p}|B_{2R}|^{1-1/p}.
\end{align*}
Two integrations by parts move $-\LH$ to the cutoff, since
$\int (-Z_i^2 U)\phi_R^k=\int (Z_i U) Z_i(\phi_R^k)
=-\int U Z_i^2(\phi_R^k)$. Thus
\begin{align}
 \widehat G_R&=-\int u\LH(\phi_R^k)
 \le CR^{-2+Q(1-1/q)}\widehat F_R^{1/q},\notag\\
 \widehat F_R&=-\int v\LH(\phi_R^k)
 \le CR^{-2+Q(1-1/p)}\widehat G_R^{1/p}.\label{testpower}
\end{align}
Write $e_s=Q(1-1/s)-2$ for $s=p,q$. Substituting each bound into
the other and dividing by the positive mass to the power $1/(pq)$ yields
\begin{align*}
 \widehat G_R^{1-1/(pq)}&\le CR^{e_q+e_p/q},
 & e_q+e_p/q&=Q(1-1/(pq))-2-2/q,\\
 \widehat F_R^{1-1/(pq)}&\le CR^{e_p+e_q/p},
 & e_p+e_q/p&=Q(1-1/(pq))-2-2/p .
\end{align*}
Upon multiplication by $pq/(pq-1)$ the last two exponents become
\begin{align*}
 Q-\frac{2pq+2p}{pq-1}
 &=Q-2-\frac{2(p+1)}{pq-1}=m-\alpha,\\
 Q-\frac{2pq+2q}{pq-1}
 &=Q-2-\frac{2(q+1)}{pq-1}=m-\beta.
\end{align*}
Since $\phi_R=1$ on $B_R(c)$, these bounds prove \eqref{caps}.

\proofstep{Step 5. Source bounds for all $p,q>0$ with $pq>1$}
For this argument only the lower estimates in Step 3 are needed.
Write $G_R=\int_{B_R(c)}g$ and $F_R=\int_{B_R(c)}f$.
For any $\xi,\eta\in B_R(c)$, the triangle inequality gives
$r(\xi,\eta)\le 2R$. Restricting the two potentials to this ball gives
\[
 u(\xi)\ge c_n(2R)^{-m}G_R,\qquad
 v(\xi)\ge c_n(2R)^{-m}F_R.
\]
Power functions with positive exponents are increasing. Taking powers
$q$ and $p$ and integrating in $\xi$ yields
\begin{align*}
 F_R&\ge |B_1|R^Q\big(c_n(2R)^{-m}G_R\big)^q
       =c_1 R^{Q-mq}G_R^q,\\
 G_R&\ge |B_1|R^Q\big(c_n(2R)^{-m}F_R\big)^p
       =c_2 R^{Q-mp}F_R^p .
\end{align*}
Here $c_1,c_2>0$ are independent of the center and radius.
Substitute once in each direction to obtain
\begin{align*}
 G_R&\ge c_2 c_1^p R^{Q-mp+p(Q-mq)} G_R^{pq}
     =c_2 c_1^p R^{Q+2p-mpq} G_R^{pq},\\
 F_R&\ge c_1 c_2^q R^{Q-mq+q(Q-mp)} F_R^{pq}
     =c_1 c_2^q R^{Q+2q-mpq} F_R^{pq}.
\end{align*}
After dividing by $G_R$ and $F_R$, respectively, these give
\[
 G_R^{pq-1}\le CR^{mpq-Q-2p},\qquad
 F_R^{pq-1}\le CR^{mpq-Q-2q}.
\]
The powers of $R$ simplify by $Q=m+2$ to
\begin{align*}
 mpq-Q-2p &=m(pq-1)-2(p+1)=(pq-1)(m-\alpha),\\
 mpq-Q-2q &=m(pq-1)-2(q+1)=(pq-1)(m-\beta).
\end{align*}
Taking the positive power $1/(pq-1)$ proves \eqref{caps} also when
one exponent is at most one.

\proofstep{Step 6. The cases $d<0$ and $d=0$}
Take the center to be the origin. If $d<0$, the inequalities
$0<G_1\le G_R\le CR^d$ for $R\ge1$ are impossible as $R\to\infty$.
If $d=0$ then $\alpha=m$ and \eqref{powers} implies
\[
 mq=\beta+2,\qquad p\beta=m+2=Q.
\]
For $R\ge2$ and $\xi\in B_R$ the bound from Step 5 yields
$u(\xi)\ge c_n(2R)^{-m}G_1$. Hence
\[
 F_R\ge |B_1| R^Q\big(c_n(2R)^{-m}G_1\big)^q,\qquad
 v(\xi)\ge c_n(2R)^{-m} F_R\ge c_3 R^{2-mq}=c_3 R^{-\beta},
\]
where $c_3>0$ may depend on the fixed solution through $G_1$ but is
independent of $R$.
It follows that $g(\xi)\ge c_3^p R^{-Q}$ everywhere on $B_R$.
For $R=2^j$, $j\ge1$, integration over $B_R\setminus B_{R/2}$ gives
\[
 G_{2^j}-G_{2^{j-1}}
 \ge c_3^p R^{-Q}|B_1|(R^Q-(R/2)^Q)
 =c_3^p|B_1|(1-2^{-Q}).
\]
Summing for $1\le j\le k$ gives a lower bound growing linearly in $k$
for $G_{2^k}$, contradicting the uniform upper bound in \eqref{caps}.

\proofstep{Step 7. Estimates at infinity}
We now have $d>0$. For either $(b,\lambda)=(g,\alpha)$ or
$(b,\lambda)=(f,\beta)$, \eqref{caps} gives
$\int_{B_s(\xi)}b\le Cs^{m-\lambda}$. For
$D_j=\{\eta:2^jR<r(\xi,\eta)\le2^{j+1}R\}$ this implies
\begin{align*}
 \int_{D_j}K(\xi,\eta)b(\eta)\dd\eta
 &\le c_n(2^jR)^{-m}\int_{B_{2^{j+1}R}(\xi)}b\\
 &\le C(2^jR)^{-m}(2^{j+1}R)^{m-\lambda}
   =C2^{m-\lambda}2^{-j\lambda}R^{-\lambda}.
\end{align*}
Spheres have zero volume. Since $\lambda>0$, summing over $j\ge0$
introduces the finite factor $(1-2^{-\lambda})^{-1}$. This proves
both estimates in \eqref{tails} uniformly in the pole.

\proofstep{Step 8. Distributional and pointwise properties of the remainder}
Take $(U,b)=(u,g)$ or $(v,f)$ and retain the corresponding $\lambda$
from Step 7. Put $h=U-Kb$. By Step 3, $0\le h\le U$ pointwise.
For every $\varphi\in C_c^\infty(\HH)$, Tonelli's theorem gives
\[
 \iint K(\xi,\eta)b(\eta)|\LH\varphi(\xi)|\dd\eta\dd\xi
 \le\int U|\LH\varphi|<\infty.
\]
Use Fubini, the symmetry of $K$ and the fundamental solution identity
in Step 3 to compute
\begin{align*}
 \int Kb(\xi)(-\LH\varphi)(\xi)\dd\xi
 &=\int b(\eta)\left(\int K(\eta,\xi)(-\LH\varphi)(\xi)\dd\xi\right)\dd\eta\\
 &=\int b(\eta)\varphi(\eta)\dd\eta
 =\int U(\xi)(-\LH\varphi)(\xi)\dd\xi .
\end{align*}
Thus $\LH h=0$ in distributions.

For pointwise continuity fix a compact set $D$ of poles. Choose smooth
cutoffs of $r(\xi,\eta)$ which vanish for $r\le a$ or $r\ge 2R$,
equal one for $2a\le r\le R$, and have values in $[0,1]$, with
$0<a<1/2<R/2$. The resulting truncated potential is continuous on $D$
by dominated convergence, since $\eta$ stays in a fixed compact set
for fixed $R$, away from the singularity when the integrand is nonzero.
The error, uniformly on $D$, is at most
\[
 c_n \sup_{\{\eta:r(\eta,D)\le1\}}b(\eta)\, A_0(2a)^2/2
   + C R^{-\lambda},
 \qquad r(\eta,D)=\inf_{\xi\in D} r(\eta,\xi),
\]
by Steps 3 and 7. It tends to zero as $a\downarrow0$, $R\to\infty$.
Consequently $h$ is continuous. The $Z_i$ and their brackets span
the tangent space since $[Z_j,Z_{n+j}]=-4T$. Hypoellipticity
\cite{hor} gives a smooth representative of $h$, which agrees everywhere
with $h$ by continuity.

\proofstep{Step 9. Averaging the harmonic remainder}
Apply \eqref{green} with $U=h$ and $F=0$. For every $s>0$,
\[
 h(\xi)=c_nm s^{1-Q}\int_{\Sigma_s(\xi)}
       h|\nh\rho_\xi|^2\dd\sigma_{\xi,s}.
\]
Choose $\chi_0\ge0$ in $C_c^\infty((1/2,1))$ with integral one.
Multiply by $R^{-1}\chi_0(s/R)$ and integrate over $s>0$. Coarea gives
\begin{align*}
 h(\xi)
 &= c_nm \int h(\eta)R^{-1}\chi_0(\rho_\xi(\eta)/R)
              \rho_\xi(\eta)^{1-Q}|\nh\rho_\xi(\eta)|^2\dd\eta\\
 &=\int h(\eta)\omega_R(\xi^{-1}\eta)\dd\eta ,
\end{align*}
where
\[
 \omega(\zeta)=c_nm\chi_0(\rho(\zeta))\rho(\zeta)^{1-Q}
                   |\nh\rho(\zeta)|^2,\qquad
 \omega_R(\zeta)=R^{-Q}\omega(\delta_{1/R}\zeta).
\]
We extend $\omega$ by zero near the origin. Step 1 gives
$\omega(\zeta^{-1})=\omega(\zeta)$, since both $\rho$ and $|z|^2/\rho^2$
are invariant under inversion. This smooth kernel is supported in $B_1$
and has integral one by applying the same formula to $h\equiv1$.

Apply the averaging formula again at the integration point. All
integrands are nonnegative, and the substitution $\eta=\xi\tau$ gives
\begin{align*}
 h(\xi)
 &=\int h(\zeta)
     \left(\int \omega_R(\xi^{-1}\eta)\omega_R(\eta^{-1}\zeta)\dd\eta\right)\dd\zeta\\
 &=\int h(\zeta)\,R^{-Q}L(\delta_{1/R}(\xi^{-1}\zeta))\dd\zeta,\\
 L(y)&=\int\omega(\tau)\omega(\tau^{-1}y)\dd\tau .
\end{align*}
Indeed, dilating $\tau=\delta_R x$ in the inner integral cancels
one of the factors $R^{-Q}$. The continuous function $L$ satisfies
$L(0)=\int\omega(\tau)^2\dd\tau>0$. Fix $\theta\in(0,1)$ so that
$L\ge L(0)/2$ on $B_\theta$. Restricting the last average to this
range and using $h\ge0$ yields
\[
 \int_{B_{\theta R}(\xi)}h\le \frac{2R^Q}{L(0)}h(\xi).
\]

\proofstep{Step 10. Derivative of the average and vanishing of the constant}
Use the single average at scale $s=\theta R$. The curve
$\xi(\tau e_i,0)$ has initial velocity $Z_i(\xi)$, and
\[
 (\xi(\tau e_i,0))^{-1}\eta=(-\tau e_i,0)(\xi^{-1}\eta).
\]
For $\xi^{-1}\eta=(z,t)$ the last expression equals
$(z-\tau e_i,t-2\tau(Jz)_i)$. Thus differentiation in $\xi$ acts on
the kernel by the negative right invariant field
$\widetilde Z_i=\partial_{z_i}+2(Jz)_iT$. Explicitly,
\[
 Z_i^\xi[\omega_s(\xi^{-1}\eta)]
 =-s^{-Q-1}(\widetilde Z_i\omega)(\delta_{1/s}(\xi^{-1}\eta)).
\]
The factor $s^{-1}$ follows from differentiating $z/s$ and $t/s^2$
and using $(Jz)_i/s=(J(z/s))_i$. For fixed $s$ the kernels and
derivatives are uniformly bounded and compactly supported in $\eta$
for poles in a compact neighborhood of $\xi$. Differentiating under
the integral and using Step 9 now gives
\[
 |Z_i h(\xi)|\le \|\widetilde Z_i\omega\|_\infty
        (\theta R)^{-Q-1}\int_{B_{\theta R}(\xi)}h
 \le C R^{-1}h(\xi).
\]
Let $R\to\infty$ with $\xi$ fixed. Then $Z_i h=0$ for every $i$,
so $-4Th=[Z_1,Z_{n+1}]h=0$ and
$\partial_{z_i}h=Z_i h+2(Jz)_iTh=0$. Connectedness makes $h$ a
nonnegative constant.

If $u-Kg=A>0$, then $u\ge A$ and \eqref{caps} implies
$A^q|B_1|\le R^{-Q}\int_{B_R}f\le CR^{-2-\beta}$.
If $v-Kf=B>0$, then $v\ge B$ and
$B^p|B_1|\le R^{-Q}\int_{B_R}g\le CR^{-2-\alpha}$.
Both right sides tend to zero as $R\to\infty$. Therefore both
remainders vanish and \eqref{pot} follows.
\end{proof}

\begin{remark}\label{smallpq}
For $p,q>0$ with $pq\le1$ we can use Steps 1--3 and the first part
of Step 5 without introducing $\alpha$ or $\beta$. At the center $c$,
restriction of the potential to $B_R(c)$ gives
$u(c)\ge c_nR^{-m}G_R$. Thus $0<G_R\le c_n^{-1}u(c)R^m$.
Since $pq-1\le0$, the map $s\mapsto s^{pq-1}$ is nonincreasing on
$(0,\infty)$, including the constant case $pq=1$. Combining with
the elimination inequality in Step 5, we have
\[
 (c_n^{-1}u(c))^{pq-1}R^{m(pq-1)}
 \le G_R^{pq-1}\le C R^{mpq-Q-2p}.
\]
Division by $R^{m(pq-1)}$ leaves the power
$mpq-Q-2p-m(pq-1)=m-Q-2p=-2(p+1)<0$ on the right. Letting $R\to\infty$
contradicts positivity of the fixed left side. For nonnegative
solutions the reduction to a positive pair or the zero pair is given
in Section~\ref{sec:proof}.
\end{remark}

\subsection{Truncation along the central direction}

\subsubsection*{Two marginals and the phase shift}
Assume from now on that $d>0$. Lemma~\ref{mass} permits us to define,
as in the potential method of \cite{oai}, the positive measure
\begin{equation}\label{measure}
 \dd\mu(\xi,\eta)=f(\xi)K(\xi,\eta)g(\eta)\dd\xi\dd\eta .
\end{equation}
Its value on the diagonal is zero since the density is locally
integrable and the diagonal has product Lebesgue measure zero. In
fact, for every nonnegative measurable $\varphi$, Tonelli's theorem
and \eqref{pot} give
\begin{align*}
 \iint\varphi(\xi)\dd\mu
 &=\int \varphi(\xi) f(\xi)
       \left(\int K(\xi,\eta)g(\eta)\dd\eta\right)\dd\xi
   =\int\varphi u^q u=\int\varphi u^{q+1},\\
 \iint\varphi(\eta)\dd\mu
 &=\int \varphi(\eta) g(\eta)
       \left(\int K(\eta,\xi)f(\xi)\dd\xi\right)\dd\eta
   =\int\varphi v^p v=\int\varphi v^{p+1}.
\end{align*}
In the second line we used symmetry in the two variables.
In terms of the projections $\pi_1(\xi,\eta)=\xi$ and $\pi_2(\xi,\eta)=\eta$
these identities read
\begin{equation}\label{marg}
 (\pi_1)_\#\mu=u^{q+1}\dd\xi,\qquad
 (\pi_2)_\#\mu=v^{p+1}\dd\eta .
\end{equation}
Taking $\varphi=\ind_D$ gives
\[
 \mu\big((D\times\HH)\cup(\HH\times D)\big)
 \le\mu(D\times\HH)+\mu(\HH\times D)=\E(D).
\]
This quantity is finite for bounded $D$ by continuity of $u,v$.
The argument will only use such local finiteness.

For $z\ne w$ fix the horizontal coordinates and write
\[
 h=z-w,\qquad \omega=t-s+2\ip{Jw}z,\qquad
 k(\omega)=c_n(|h|^4+\omega^2)^{-m/4},\qquad
 D=\frac{\omega^2}{|h|^4+\omega^2}.
\]
Here $D$ denotes a scalar between zero and one. The group law gives
$r^4=|h|^4+\omega^2$ and $K=k(\omega)$. The restriction $z\ne w$
keeps $k$ smooth along the whole line and excludes only a null set
of horizontal pairs. Differentiation yields
\[
 k'(\omega)
 =-\frac m4 c_n(|h|^4+\omega^2)^{-m/4-1}\,2\omega
 =-\frac m2\frac{\omega}{|h|^4+\omega^2}K .
\]
Since $\partial_t\omega=1$ and $\partial_s\omega=-1$, we obtain
\begin{equation}\label{vertical}
 \partial_tK=-\partial_s K=k'(\omega),\qquad
 -\omega k'(\omega)=\frac m2 D K .
\end{equation}

To see why the direction of truncation matters, take $a\in\RR^m$.
The horizontal curve $\xi(\tau a,0)$ has coordinates
$(z+\tau a,t-2\tau\ip{Jz}a)$. Hence the two components of
$\eta^{-1}(\xi(\tau a,0))$ are
\begin{align*}
 h(\tau)&=z+\tau a-w=h+\tau a,\\
 \omega(\tau)&=t-2\tau\ip{Jz}a-s+2\ip{Jw}{z+\tau a}
       =\omega-2\tau\ip{Jh}a .
\end{align*}
For $h=(1,0)$ and $a=(0,1)$ in one coordinate plane, with
$\omega=1$, the fourth power of the distance is
\[
 P(\tau)=(1+\tau^2)^2+(1-2\tau)^2
        =\tau^4+6\tau^2-4\tau+2.
\]
If $P$ were even about a center $b$, the coefficient of $x^3$ in
$P(b+x)$ would be $4b=0$. At $b=0$ the linear coefficient is
$-4\ne0$. The kernel has the same obstruction since $P\mapsto
c_n P^{-m/4}$ is injective for $P>0$. By contrast, the line
$\xi(0,\tau)=(z,t+\tau)$ leaves $h$ unchanged and sends $\omega$
to $\omega+\tau$. Thus $\tau\mapsto k(\omega+\tau)$ is even about
$-\omega$.

\begin{lemma}[Central intervals]\label{interval}
Let $I,J'$ be bounded open intervals in the $t$ and $s$ variables,
respectively. Write $k_I$ for the arithmetic mean of $K$ at the two
$t$-endpoints and $k_{J'}$ for its mean at the two $s$-endpoints.
Then
\begin{equation}\label{intervaleq}
 \int_{I\times J'}(2K-k_I-k_{J'})\dd t\dd s
 \le \frac m2\int_{I\times J'}D K\dd t\dd s .
\end{equation}
Moreover, for $U>0$ of class $C^1$, $\ell>0$ and
$H\in C_c^\infty(\HH)$,
\begin{align}
 -\int U^\ell H TU
 &=\int_{\RR^m}\int_0^\infty
     \sum_{I\in\mathcal I_\tau(z)}
       \int_I (U-\tau)TH\dd t\,\D(\tau^\ell)\dd z \notag\\
 &=\frac1{\ell+1}\int U^{\ell+1}TH ,
 \label{layer}
\end{align}
where $\mathcal I_\tau(z)$ consists of all connected components of
$\{t:U(z,t)>\tau\}$.
\end{lemma}

\begin{proof}
\leavevmode\pdfbookmark[3]{Interval endpoints and level integration}{proof-interval}%
\emph{Step 1. Boundary terms on a rectangle.}
Write $I=(a_-,a_+)$ and $J'=(b_-,b_+)$, with midpoints $t_I,s_{J'}$
and half lengths $A=(a_+-a_-)/2$, $B=(b_+-b_-)/2$.
Suppressing the fixed $z,w$, the endpoint means are
\[
 k_I(s)=\frac{K(a_-,s)+K(a_+,s)}2,\qquad
 k_{J'}(t)=\frac{K(t,b_-)+K(t,b_+)}2 .
\]
Integration by parts with $s$ fixed gives
\begin{align*}
 \int_I(t-t_I)\partial_tK\dd t
 &=[(t-t_I)K(t,s)]_{a_-}^{a_+}-\int_I K(t,s)\dd t\\
 &=A\{K(a_+,s)+K(a_-,s)\}-\int_I K(t,s)\dd t\\
 &=\int_I(k_I(s)-K(t,s))\dd t .
\end{align*}
For fixed $t$ the same calculation at $b_\pm$ gives
\[
 \int_{J'}(s-s_{J'})\partial_s K\dd s
 =B\{K(t,b_+)+K(t,b_-)\}-\int_{J'}K(t,s)\dd s
 =\int_{J'}(k_{J'}(t)-K(t,s))\dd s .
\]
Integrate the first formula in $s$, the second in $t$, and add
their negatives. With $\omega_0=t_I-s_{J'}+2\ip{Jw}z$ this gives
\begin{align*}
 \int_{I\times J'}(2K-k_I-k_{J'})\dd t\dd s
 &=-\int_{I\times J'}\big((t-t_I)-(s-s_{J'})\big)k'(\omega)\dd t\dd s\\
 &=-\int_{I\times J'}(\omega-\omega_0)k'(\omega)\dd t\dd s\\
 &=\frac m2\int_{I\times J'}D K\dd t\dd s
        +\omega_0\int_{I\times J'} k'(\omega)\dd t\dd s ,
\end{align*}
where the last equality uses \eqref{vertical}.

\proofstep{Step 2. Sign of the shift term}
Put $x=t-t_I$, $y=s-s_{J'}$ and $\lambda=x-y$.
For fixed $\lambda$, the allowed $x$ form the intersection of
$(-A,A)$ with $(\lambda-B,\lambda+B)$. The map
$(x,y)\mapsto(x,\lambda)$ has absolute Jacobian one. The length of
this intersection is
\[
 L(\lambda)=
 \begin{cases}
 2\min\{A,B\},&|\lambda|\le |A-B|,\\
 A+B-|\lambda|,& |A-B|<|\lambda|<A+B,\\
 0,&|\lambda|\ge A+B .
 \end{cases}
\]
Indeed the shorter interval is contained in the longer one in the
first case, only the two nearer endpoints delimit the overlap in
the second, and the intervals are disjoint in the third.
Consequently $L$ is even and nonincreasing on $[0,\infty)$. Changing
variables $r_0=\omega_0+\lambda$ and using the oddness of $k'$ gives
\begin{align*}
 \int_{I\times J'} k'(\omega)\dd t\dd s
 &=\int_{\RR} k'(\omega_0+\lambda)L(\lambda)\dd\lambda\\
 &=\int_0^\infty k'(r_0)
        \{L(r_0-\omega_0)-L(r_0+\omega_0)\}\dd r_0 .
\end{align*}
If $\omega_0>0$ then $|r_0-\omega_0|\le |r_0+\omega_0|$ on this
half-line, and the difference in braces is nonnegative. The integral
is nonpositive because $k'(r_0)\le0$. For $\omega_0<0$ the difference
is nonpositive and the integral is nonnegative. For $\omega_0=0$
the multiplier vanishes. In all three cases the product with
$\omega_0$ is nonpositive, proving \eqref{intervaleq}.

\proofstep{Step 3. Decomposition into complete superlevel intervals}
For $\ell>0$ put $\D(\tau^\ell)=\ell\tau^{\ell-1}\dd\tau$ on
$\tau>0$. For every $b>0$ the improper integral at zero is finite,
since $\int_a^b\ell\tau^{\ell-1}\dd\tau=b^\ell-a^\ell\to b^\ell$
as $a\downarrow0$. Thus
\[
 U^\ell=\int_0^\infty \ind_{\{U>\tau\}}\D(\tau^\ell).
\]
This expansion may be inserted in the left side of \eqref{layer}.
Indeed the absolute integral after the substitution is
$\int |H\,TU| U^\ell<\infty$, since $U,TU$ are continuous and $H$
is compactly supported. Fubini's theorem therefore gives
\[
 -\int U^\ell H TU
 =\int_{\RR^m}\int_0^\infty
   \left(-\int_{\{t:U(z,t)>\tau\}} H(z,t)TU(z,t)\dd t\right)
              \D(\tau^\ell)\dd z.
\]

For fixed $z,\tau$, the set in the inner integral is open. Its
connected components are open intervals and there are at most
countably many, since each contains a distinct rational number.
For $I=(a,b)$ one such interval, suppose $a$ is finite.
Continuity and a sequence from $I$ converging to $a$ imply
$U(z,a)\ge\tau$. Strict inequality would give a neighborhood of
$a$ inside the superlevel set and contradict maximality of $I$.
Thus $U(z,a)=\tau$, and the same argument gives $U(z,b)=\tau$
when $b$ is finite. For an infinite endpoint the product $H(U-\tau)$
is zero sufficiently far along the line. On $I$ we may therefore write
\begin{align*}
 -\int_I H TU\dd t
 &=-\int_I H T(U-\tau)\dd t\\
 &=-[H(U-\tau)]_a^b+\int_I (U-\tau)TH\dd t
   =\int_I (U-\tau)TH\dd t .
\end{align*}
This computation remains valid if $I$ is a half-line or the entire
line, by first cutting at points outside the support of $H$.
The terms on each side are absolutely summable by disjointness.
The sum on the right equals $\int_{\RR}(U-\tau)_+TH\dd t$ and is
measurable in $(z,\tau)$ without selecting a measurable ordering of
components. This proves the first equality of \eqref{layer}.

\proofstep{Step 4. Integration of the levels}
At each point, writing $b=U(z,t)$, we calculate
\begin{align*}
 \int_0^\infty (b-\tau)_+\,\D(\tau^\ell)
 &=b\int_0^b\ell\tau^{\ell-1}\dd\tau
      -\ell\int_0^b \tau^\ell\dd\tau\\
 &=b^{\ell+1}-\frac{\ell}{\ell+1}b^{\ell+1}
   =\frac{b^{\ell+1}}{\ell+1}.
\end{align*}
By Tonelli's theorem with $|TH|$, the integral of the absolute
values of the resulting integrands is bounded by
$\int U^{\ell+1}|TH|/(\ell+1)<\infty$. Fubini now allows the same
calculation with $TH$, proving the last equality in \eqref{layer}.
\end{proof}

\subsubsection*{What the central comparison gives}
Take $U=u$ and a bounded component $I=(a_-,a_+)$ of a fixed
superlevel set on the line above $z$. With
$\xi_\pm=(z,a_\pm)$ the potential identity gives
\begin{align*}
 \int_{\RR^m}\int_{\RR} k_I(s)g(w,s)\dd s\dd w
 &=\tfrac12\int_{\HH}
     \big(K(\xi_-,\eta)+K(\xi_+,\eta)\big)g(\eta)\dd\eta\\
 &=\tfrac12\{u(\xi_-)+u(\xi_+)\}=\tau .
\end{align*}
Here $k_I$ depends on the horizontal pair $z,w$, whereas the endpoints
are independent of the opposing point $(w,s)$. For a bounded component
$J'=(b_-,b_+)$ of $\{s:v(w,s)>\tau'\}$ the same reasoning in the
other variable gives
\[
 \int_{\RR^m}\int_{\RR} k_{J'}(t) f(z,t)\dd t\dd z
 =\tfrac12\{v(w,b_-)+v(w,b_+)\}=\tau'.
\]
Choosing the endpoints as functions of the opposing integration
variable would invalidate this use of \eqref{pot}.

The central coordinate has dilation weight two. Multiplying the
kernel term in \eqref{vertical} by two gives $mD K$, with
$D=0$ when $\omega=0$ and $h\ne0$. The missing contribution can
be read off from the full dilation of $(h,\omega)$. For
$\mathcal K(h,\omega)=c_n(|h|^4+\omega^2)^{-m/4}$,
\[
 -h\cdot\nabla_h\mathcal K
  =m\frac{|h|^4}{|h|^4+\omega^2}\mathcal K=m(1-D)\mathcal K,
 \qquad -2\omega\partial_\omega\mathcal K=mD\mathcal K.
\]
Only their sum gives the constant multiple $m\mathcal K$ at every
pair. Thus \eqref{intervaleq} identifies the limitation of the
central comparison. In the proof below we use the exact level
identity \eqref{layer} for $(U,\ell)=(u,q)$ and $(v,p)$, and
construct a horizontal part of the test field that preserves the
cancellation in the full variation. We do not replace $D$ by a
positive lower bound.

\subsection{Contact test fields and the two-point identity}
The central truncation in \eqref{layer} gives the contribution of the
derivative $T$. We now determine the horizontal derivatives to be used
with it. We first carry out the calculation in the differential
equations. We then derive a second expression for the same nonlinear
integral by varying both variables of the potential kernel. The latter
expression will be used in the annular estimates.

\subsubsection*{Determination of the horizontal part}
For a real function $H\in C_c^\infty(\HH)$ set
\begin{equation}\label{field}
 A=\tfrac14 J\nh H,\qquad
 X_H=H T+A\cdot\nh=H T+\sum_{j=1}^m A_jZ_j.
\end{equation}
Write $X=X_H$ and $\divh A=\sum_i Z_i A_i$. We claim that
\begin{equation}\label{comm}
 [Z_i,X]=\sum_j (Z_i A_j)Z_j,\qquad
 \divh A=nTH,\qquad \Div X=(n+1)TH .
\end{equation}
To see how the choice of $A$ arises, first allow arbitrary smooth
coefficients $A_j$. On a smooth function $\varphi$ the product rule gives
\begin{align*}
 Z_i(X\varphi)
  &=(Z_iH)T\varphi+H Z_iT\varphi
   +\sum_j (Z_iA_j)Z_j\varphi+\sum_j A_jZ_iZ_j\varphi,\\
 X(Z_i\varphi)
  &=H T Z_i\varphi+\sum_j A_jZ_jZ_i\varphi.
\end{align*}
The coefficients of $Z_i$ are independent of $t$, so $[Z_i,T]=0$.
Using $[Z_i,Z_j]=4J_{ij}T$ in the difference, we obtain
\[
 [Z_i,X]\varphi
 =\sum_j(Z_iA_j)Z_j\varphi
   +\left(Z_iH+4\sum_jJ_{ij}A_j\right)T\varphi .
\]
The contact condition requires each of these commutators to be
horizontal. Thus $\nh H+4JA=0$. Multiplication by $J$ and the
identity $J^2=-I_m$ give $4A=J\nh H$. This determines the
horizontal coefficients uniquely for a given $H$ and proves the
first identity in \eqref{comm}.

For the divergence, the entries of $J$ are constant, and hence
\[
 \divh A=\tfrac14\sum_{i,j}J_{ij} Z_iZ_jH .
\]
Interchanging the two summation indices and using $J_{ji}=-J_{ij}$
gives
\[
 \sum_{i,j}J_{ij}Z_iZ_jH
 =\sum_{i,j}J_{ji}Z_jZ_iH
 =-\sum_{i,j}J_{ij}Z_jZ_iH .
\]
Averaging the original sum and the last expression yields
\begin{align*}
 \divh A
 &=\tfrac18\sum_{i,j}J_{ij}(Z_iZ_j-Z_jZ_i)H
   =\tfrac18\sum_{i,j}J_{ij}(4J_{ij}TH)\\
 &=\tfrac12\operatorname{tr}(J^{\mathsf T}J)TH
   =\tfrac m2 TH=nTH.
\end{align*}
Finally $\Div T=\Div Z_j=0$ with respect to Haar measure. Applying
$\Div(bY)=Yb+b\Div Y$ to each summand of $X$ proves
$\Div X=TH+\divh A=(n+1)TH$.

\subsubsection*{The nonlinear terms and the local Rellich identity}
Let $U>0$ be of class $C^1$ and $\ell>0$. The central part of
$-\int U^\ell XU$ is $\int U^{\ell+1}TH/(\ell+1)$ by
\eqref{layer}. Since $Z_j(U^{\ell+1})=(\ell+1)U^\ell Z_jU$
and $A_j$ has compact support, its horizontal part is
\[
 -\sum_j\int U^\ell A_jZ_jU
 =-\frac1{\ell+1}\sum_j\int A_j Z_j(U^{\ell+1})
 =\frac1{\ell+1}\int U^{\ell+1}\divh A .
\]
Adding gives
\begin{equation}\label{pressure}
 -\int U^\ell XU
 =\frac1{\ell+1}\int U^{\ell+1}(TH+\divh A)
 =\frac1{\ell+1}\int U^{\ell+1}\Div X.
\end{equation}
No boundary integrals at infinity arise here because $H$ and $A$ are
compactly supported.

Put
\[
 a=\frac1{q+1},\qquad b=\frac1{p+1},\qquad
 P=a u^{q+1}+b v^{p+1},\qquad \gamma=Q(a+b)-m.
\]
By \eqref{powers}, $a=\alpha/(Q+\sigma)$ and
$b=\beta/(Q+\sigma)$. Using $\alpha+\beta=m+\sigma$ and
$Q-m=2$ gives the exact coefficient
\[
 \gamma
 =\frac{Q(\alpha+\beta)-m(Q+\sigma)}{Q+\sigma}
 =\frac{Q(m+\sigma)-mQ-m\sigma}{Q+\sigma}
 =\frac{2\sigma}{Q+\sigma}.
\]
Since $Q+\sigma=\alpha+\beta+2>0$, the sign of $\gamma$ is
the sign of $\sigma$. In particular, $\gamma>0$ precisely under
the strict subcriticality condition \eqref{sub}.

Since $u,v\in C^2$ and $X$ is smooth with compact support,
$Xv$ and $Xu$ are admissible $C_c^1$ test functions. Testing
$-\LH u=g$ by $Xv$ and $-\LH v=f$ by $Xu$ gives
\begin{align*}
 \int g Xv&=-\sum_i\int (Z_i^2u)Xv
              =\sum_i\int Z_i u\, Z_i(Xv),\\
 \int f Xu&=-\sum_i\int (Z_i^2v)Xu
              =\sum_i\int Z_i v\, Z_i(Xu).
\end{align*}
Applying \eqref{pressure} first to $(v,p)$ and then to $(u,q)$ yields
\[
 \int (g Xv+f Xu)
 =-b\int v^{p+1}\Div X-a\int u^{q+1}\Div X
 =-\int P\Div X .
\]
To expand the gradient terms, use $Z_i(Xv)=X(Z_iv)+[Z_i,X]v$
and the corresponding equation for $u$. For each $i$,
\begin{align*}
 &Z_i u\,Z_i(Xv)+Z_i v\,Z_i(Xu)\\
 &\quad=Z_i u\,X(Z_iv)+Z_i v\,X(Z_iu)
             +Z_i u\,[Z_i,X]v+Z_i v\,[Z_i,X]u\\
 &\quad=X(Z_i u\,Z_i v)
       +\sum_j (Z_i A_j)(Z_i u\, Z_j v+Z_i v\, Z_j u).
\end{align*}
Write $W=\sum_i Z_i u\,Z_i v$. The field $WX$ is compactly
supported, so $0=\int\Div(WX)=\int XW+\int W\Div X$.
Summing the preceding formula over $i$, integrating and multiplying
both sides of the tested identity by $-1$ now gives
\begin{align}
 \int P\Div X
 &=\int \ip{\nh u}{\nh v}\Div X \notag\\
 &\quad-\int\sum_{i,j}(Z_i A_j)
       (Z_i u\, Z_j v+Z_i v\, Z_j u).
 \label{local}
\end{align}
In particular, the commutators in this identity involve only
horizontal derivatives of the two unknowns.

\subsubsection*{The kernel under simultaneous variation}
For $\xi\ne\eta$ define
\[
 \mathcal V_X(\xi,\eta)
 =a\Div X(\xi)+b\Div X(\eta)
   +\frac{(X_\xi+X_\eta)K(\xi,\eta)}{K(\xi,\eta)} .
\]
Here the subscripts indicate the variable on which the field acts.
By \eqref{marg},
\begin{align*}
 \iint \big(a\Div X(\xi)+b\Div X(\eta)\big)\dd\mu
 &=a\int u^{q+1}\Div X+b\int v^{p+1}\Div X\\
 &=\int P\Div X.
\end{align*}
It remains to express the negative of this integral by the derivative
of the kernel. We derive this directly from the potential equations
to avoid differentiating a singular kernel in one variable at a time.

\begin{lemma}[Simultaneous variation]\label{var}
Let $\Gamma$ be a horizontal curve joining $\eta$ to $\xi$ of length
at most $C_*r(\xi,\eta)$ and let
$D_\Gamma=\sup_{\Gamma}|\nh A|$, where $\nh A=(Z_iA_j)_{ij}$
is equipped with the Euclidean matrix norm.
For $\lambda\ge0$ and $K_\lambda=c_n(r^4+\lambda^4)^{-m/4}$,
\begin{equation}\label{variationbound}
 |(X_\xi+X_\eta)K_\lambda|\le C D_\Gamma K
 \quad(\xi\ne\eta).
\end{equation}
In particular $|\mathcal V_X|\le C D_\Gamma$ and
\begin{equation}\label{interaction}
 \boxed{\displaystyle\iint\mathcal V_X\dd\mu=0.}
\end{equation}
\end{lemma}

\begin{proof}
\leavevmode\pdfbookmark[3]{Simultaneous variation and removal of the regularization}{proof-var}%
\emph{Step 1. Differentiate the horizontal difference and the central phase.}
Write $\dot F=(X_\xi+X_\eta)F$ and recall $h=z-w$,
$\omega=t-s+2\ip{Jw}z$. These expressions make sense also for $z=w$
when $t\ne s$. In Euclidean coordinates the field at $\xi$ is
\[
 X_\xi=A(\xi)\cdot\nabla_z+
             \big(H(\xi)-2\ip{Jz}{A(\xi)}\big)\partial_t.
\]
At $\eta$ one replaces $(z,t)$ by $(w,s)$. Thus
$\dot z=A(\xi)$, $\dot w=A(\eta)$, and
\begin{align*}
 X_\xi\omega
 &=H(\xi)-2\ip{Jz}{A(\xi)}+2\ip{Jw}{A(\xi)}
   =H(\xi)-2\ip{Jh}{A(\xi)},\\
 X_\eta\omega
 &=-H(\eta)+2\ip{Jw}{A(\eta)}+2\ip{JA(\eta)}{z}\\
 &=-H(\eta)+2\ip{Jw}{A(\eta)}-2\ip{Jz}{A(\eta)}
   =-H(\eta)-2\ip{Jh}{A(\eta)}.
\end{align*}
Subtracting the horizontal velocities and adding the phase derivatives
gives
\begin{align}
 \dot h&=A(\xi)-A(\eta),\notag\\
 \dot\omega&=H(\xi)-H(\eta)
        -2\ip{Jh}{A(\xi)+A(\eta)} . \label{phase}
\end{align}

\proofstep{Step 2. Estimate the phase difference along $\Gamma$}
Orient $\Gamma$ from $\eta$ to $\xi$ and parametrize it by horizontal
arclength $\tau\in[0,L]$, where $L\le C_*r$. Denote its horizontal
projection by $z_\Gamma$ and write $e(\tau)=z_\Gamma'(\tau)$.
Horizontality and arclength give, for almost every $\tau$,
\[
 \Gamma'(\tau)=\sum_i e_i(\tau)Z_i(\Gamma(\tau)),\qquad |e(\tau)|=1 .
\]
In particular, for $0\le\tau_1\le\tau_2\le L$,
\begin{align*}
 |A(\Gamma(\tau_2))-A(\Gamma(\tau_1))|
 &\le\int_{\tau_1}^{\tau_2}
   \left|\sum_i e_i(\tau)(Z_iA)(\Gamma(\tau))\right|\dd\tau\\
 &\le\int_{\tau_1}^{\tau_2}|e(\tau)|\,|\nh A(\Gamma(\tau))|\dd\tau
 \le(\tau_2-\tau_1)D_\Gamma.
\end{align*}
Taking $\tau_1=0$ and $\tau_2=L$ proves
$|\dot h|\le LD_\Gamma$. Define
$A_*=(A(\xi)+A(\eta))/2$. Applying the same estimate to the
segments $[0,\tau]$ and $[\tau,L]$ gives
\[
 |A(\Gamma(\tau))-A_*|
 \le\tfrac12\big(\tau D_\Gamma+(L-\tau)D_\Gamma\big)
 =\tfrac L2D_\Gamma .
\]
By the contact condition and skew symmetry,
\begin{align*}
 \frac{\D}{\D\tau}H(\Gamma(\tau))
 &=\ip{\nh H(\Gamma(\tau))}{e(\tau)}
   =-4\ip{JA(\Gamma(\tau))}{e(\tau)}
   =4\ip{Je(\tau)}{A(\Gamma(\tau))}.
\end{align*}
Since $\int_0^L e(\tau)\dd\tau=z-w=h$, the contribution of the
constant $A_*$ is exactly
\[
 4\int_0^L\ip{Je(\tau)}{A_*}\dd\tau
 =4\ip{Jh}{A_*}
 =2\ip{Jh}{A(\xi)+A(\eta)}.
\]
It cancels the last term of \eqref{phase}. Consequently
\begin{align*}
 \dot\omega
 &=4\int_0^L\ip{Je(\tau)}{A(\Gamma(\tau))-A_*}\dd\tau,\\
 |\dot\omega|
 &\le 4\int_0^L \tfrac L2 D_\Gamma\dd\tau
 =2 L^2D_\Gamma\le 2 C_*^2r^2D_\Gamma .
\end{align*}
This cancellation supplies a second power of $r$ in the central variable.

\proofstep{Step 3. Uniform control of the regularized derivative}
Put $S=r^4=|h|^4+\omega^2$. From $|h|\le r$ and $|\omega|\le r^2$,
\begin{align*}
 |\dot S|
 &=\left|4|h|^2\ip h{\dot h}+2\omega\dot\omega\right|\\
 &\le 4r^3 LD_\Gamma+4r^2 L^2 D_\Gamma
 \le (4 C_*+4 C_*^2)r^4D_\Gamma .
\end{align*}
For $\lambda\ge0$ and $r>0$ the chain rule now gives
\[
 |\dot K_\lambda|
 =\frac m4 K_\lambda\frac{|\dot S|}{S+\lambda^4}
 \le C K_\lambda \frac{r^4}{r^4+\lambda^4}D_\Gamma
 \le C K D_\Gamma ,
\]
since $K_\lambda\le K$ and $r^4/(r^4+\lambda^4)\le1$.
This proves \eqref{variationbound}. At either endpoint $x$ of $\Gamma$,
\[
 |\Div X(x)|
 =\frac{n+1}{n}\left|\sum_i Z_i A_i(x)\right|
 \le\frac{n+1}{n}\sqrt m\,|\nh A(x)|
 \le C D_\Gamma .
\]
Taking $\lambda=0$ and dividing the kernel estimate by $K>0$
therefore proves $|\mathcal V_X|\le C D_\Gamma$.

\proofstep{Step 4. Integration by parts for fixed $\lambda>0$}
Let $S_X=\supp X$ and let $\Omega_X$ be the set of pairs with
$\xi\in S_X$ or $\eta\in S_X$. Both kernel derivatives vanish off
$\Omega_X$. By \eqref{marg} and compactness of $S_X$,
\[
 \mu(\Omega_X)\le\int_{S_X}u^{q+1}+\int_{S_X}v^{p+1}<\infty .
\]
For $r\le1$ the pairs in $\Omega_X$ lie in a fixed compact subset of
$\HH\times\HH$. There $f,g$ are bounded, and the kernel $K_\lambda$
is smooth for each fixed positive $\lambda$, even at the diagonal.
For $r\ge1$, Step 1 gives
\begin{align*}
 |X_\xi h|+|X_\eta h|&\le 2\|A\|_\infty,\\
 |X_\xi\omega|+|X_\eta\omega|&\le 2\|H\|_\infty+4r\|A\|_\infty .
\end{align*}
Applying the formula for the derivative of $S$ separately to the two
variables and using $|h|\le r$, $|\omega|\le r^2$ gives
\[
 |X_\xi S|+|X_\eta S|
 \le 8r^3\|A\|_\infty
      +2r^2(2\|H\|_\infty+4r\|A\|_\infty)
 \le C_X(r^3+r^2).
\]
It follows that
\[
 |X_\xi K_\lambda|+|X_\eta K_\lambda|
 \le C_XK\frac{r^3+r^2}{r^4+\lambda^4}
 \le C_X K(r^{-1}+r^{-2})\le 2C_X K .
\]
Multiplication by $f(\xi)g(\eta)$ gives an integrable bound on
$\Omega_X\cap\{r\ge1\}$ by the preceding mass estimate.
Fubini's theorem is therefore applicable to each differentiated
integral at fixed $\lambda>0$.

With $\eta$ fixed, the field $fX$ has compact support in $\xi$.
Integrating the divergence of $K_\lambda(\cdot,\eta)fX$ gives
\[
 \int f(\xi)X_\xi K_\lambda(\xi,\eta)\dd\xi
 =-\int K_\lambda(\xi,\eta)\Div(fX)(\xi)\dd\xi.
\]
For fixed $\xi$, the corresponding integration in $\eta$ gives
\[
 \int g(\eta)X_\eta K_\lambda(\xi,\eta)\dd\eta
 =-\int K_\lambda(\xi,\eta)\Div(gX)(\eta)\dd\eta.
\]
Multiplying the first formula by $g(\eta)$ and the second by
$f(\xi)$, integrating in the remaining variable and adding, we find
\begin{align*}
 &\iint f(\xi)g(\eta)(X_\xi+X_\eta)K_\lambda(\xi,\eta)\dd\xi\dd\eta\\
 &\qquad=-\int (K_\lambda g)\Div(fX)
          -\int (K_\lambda f)\Div(gX).
\end{align*}
Here $K_\lambda$ acts by integration in the same way as $K$.
We used $K_\lambda(\xi,\eta)=K_\lambda(\eta,\xi)$ in the second term.
The undifferentiated integrals are absolutely convergent, since
$|\Div(fX)|$ and $|\Div(gX)|$ are bounded and compactly supported,
and \eqref{pot} implies $K_\lambda g\le u$, $K_\lambda f\le v$.

\proofstep{Step 5. Removal of the regularization}
The diagonal has zero $\mu$-measure because $\mu$ has a locally
integrable density. Off the diagonal, $\dot K_\lambda\to\dot K$.
The estimate
\[
 \left|\frac{\dot K_\lambda}{K}\right|
 \le C\|\nh A\|_\infty\ind_{\Omega_X}
\]
follows from \eqref{variationbound} and holds independently of $\lambda$.
Its right side belongs to $L^1(\mu)$. On the other side of the identity,
$K_\lambda g\uparrow u$ and $K_\lambda f\uparrow v$ by monotone
convergence as $\lambda\downarrow0$. The integrable majorants
$u|\Div(fX)|$ and $v|\Div(gX)|$ then permit dominated convergence.
Thus
\begin{align*}
 \iint\frac{(X_\xi+X_\eta)K}{K}\dd\mu
 &=-\int u\Div(fX)-\int v\Div(gX)\\
 &=\int fXu+\int gXv\\
 &=-\int P\Div X.
\end{align*}
The second line follows by integrating $\Div(ufX)$ and $\Div(vgX)$,
and the last line is \eqref{pressure}. Adding the two divergence
terms computed from the marginals before the lemma gives
\eqref{interaction}.

The order of these operations matters. A bound of the form $K/r^2$
for a separate derivative has degree $-m-2=-Q$. With one point fixed,
its integral over $0<r<1$ is a positive constant times
$\int_0^1 r^{Q-1}r^{-Q}\dd r=\infty$.
After addition the bound is a multiple of $K$, whose corresponding
radial integral is $\int_0^1 r^{Q-1-m}\dd r=\int_0^1 r\dd r<\infty$.
\end{proof}

\begin{remark}\label{pure}
We compute the test field for a dilation about a point $c=(z_c,t_c)$.
Since $c^{-1}=(-z_c,-t_c)$, the central coordinate of $c^{-1}\xi$ is
\[
 t_c^*(\xi)=t-t_c+2\ip{Jz_c}z.
\]
For $H=2t_c^*$ we have $TH=2$ and
\[
 \nh H=4Jz_c-4Jz=-4J(z-z_c),\qquad
 A=\tfrac14 J\nh H=z-z_c .
\]
Thus $Z_iA_j=\delta_{ij}$ and $\Div X_H=2(n+1)=Q$.
To identify its flow, put $\Phi_\ell(\xi)=c\delta_{e^\ell}(c^{-1}\xi)$.
The group law gives
\[
 \Phi_\ell(\xi)=
 \left(z_c+e^\ell(z-z_c),\
       t_c+e^{2\ell}t_c^*(\xi)-2e^\ell\ip{Jz_c}{z-z_c}\right).
\]
Differentiating at $\ell=0$ gives the horizontal coordinate velocity
$z-z_c$ and the central coordinate velocity
$2t_c^*(\xi)-2\ip{Jz_c}{z-z_c}$. The latter equals
$H(\xi)-2\ip{Jz}{A(\xi)}$, since
$\ip{J(z-z_c)}{z-z_c}=0$. Hence $X_H$ is precisely the generator
$\Z_c$ of this group of dilations.

As $\delta_{e^\ell}$ is a group automorphism,
\begin{align*}
 \Phi_\ell(\eta)^{-1}\Phi_\ell(\xi)
 &=\big(\delta_{e^\ell}(c^{-1}\eta)\big)^{-1}
       \delta_{e^\ell}(c^{-1}\xi)
   =\delta_{e^\ell}(\eta^{-1}\xi),\\
 r(\Phi_\ell(\xi),\Phi_\ell(\eta))&=e^\ell r(\xi,\eta),\\
 K(\Phi_\ell(\xi),\Phi_\ell(\eta))&=e^{-m\ell}K(\xi,\eta).
\end{align*}
Differentiation of the last formula at $\ell=0$ gives
$(\Z_{c,\xi}+\Z_{c,\eta})K=-mK$. Therefore, whenever a compactly
supported test field $X$ agrees with this same $\Z_c$ in neighborhoods
of the two points,
\[
 \mathcal V_X(\xi,\eta)=aQ+bQ-m=\gamma .
\]
Under \eqref{sub}, this value is strictly positive because
$\gamma=2\sigma/(Q+\sigma)$ and $\sigma>0$.
This calculation is pointwise. The full field $\Z_c$ has noncompact
support, and we apply \eqref{interaction} only after localization.
\end{remark}

\section{Annular estimates with a movable dilation center}\label{sec:shell}

Throughout this section assume $p\ge q$, $pq>1$, $d>0$ and
\eqref{sub}. Then $\alpha\ge\beta$, and $d>0$ allows us to use
\eqref{pot} and \eqref{tails}. We will use $\sigma>0$ to recover
the interior energy from the interaction identity.
The annuli in this section are centered
at the origin. If the change of variables is $\xi\mapsto b\delta_R\xi$,
then
\[
 r(b\delta_R\xi,b)=R\rho(\xi),\qquad
 b\delta_R B_s=B_{Rs}(b).
\]
The same change maps the annulus of radius $s$ and half-width $w$
onto the annulus of radius $Rs$ and half-width $Rw$ about $b$.
By \eqref{scaling}, all estimates below therefore apply to the
normalized solution in the coordinates of any ball.

\subsection{Localizing the dilation}
Here $w$ denotes a positive real number. For $0<w<1/4$ and
$4w<s\le4$ set
\[
 S_w(s)=\{\xi:|\rho(\xi)-s|<w\}.
\]
Write $S_w=S_w(s)$ when $s$ is fixed. Choose $\chi\in C^\infty(\RR)$
with $0\le\chi\le1$, equal to one on $(-\infty,-1/4]$ and zero on
$[1/4,\infty)$. The center $c$ of the dilation can be chosen
independently of the annulus. With $t_c^*$ as in Remark~\ref{pure}, put
\begin{equation}\label{localH}
 \psi(\xi)=\chi((\rho(\xi)-s)/w),\qquad
 H=2t_c^*\psi,\qquad c\in B_6.
\end{equation}
The cutoff is identically one on $B_{s-w/4}$ and vanishes outside
$B_{s+w/4}$. Since $s-w/4>0$, $\psi$ is constant in a neighborhood
of the only point where $\rho$ is not smooth. Moreover $s+w/4<5$,
so $H\in C_c^\infty(B_5)$ for every allowed $c$.

Writing $c=(z_c,t_c)$ and using the definition of $Z_i$ gives
\[
 Z_i t_c^*
 =Z_i(t-t_c+2\ip{Jz_c}z)
 =-2(Jz)_i+2(Jz_c)_i=-2\big(J(z-z_c)\big)_i .
\]
By the product rule and $J^2=-I$, the horizontal coefficient in
\eqref{field} is
\begin{align*}
 A
 &=\tfrac14 J\nh(2t_c^*\psi)
   =\tfrac12\psi J\nh t_c^*+\tfrac12 t_c^*J\nh\psi\\
 &=-\psi J^2(z-z_c)+\tfrac12 t_c^*J\nh\psi
   =\psi(z-z_c)+\tfrac12 t_c^*J\nh\psi .
\end{align*}
Substituting this expression in $X_H=HT+A\cdot\nh$ and using
$\Z_c=2t_c^*T+(z-z_c)\cdot\nh$, we get
\begin{equation}\label{corrected}
 X_H=\psi\Z_c+\frac{t_c^*}{2}(J\nh\psi)\cdot\nh.
\end{equation}

To check the cancellation in \eqref{corrected}, first compute
\[
 [Z_i,\psi\Z_c]=(Z_i\psi)\Z_c+\psi[Z_i,\Z_c]
               =(Z_i\psi)\Z_c+\psi Z_i,
\]
where the last equality follows from \eqref{comm} with $A=z-z_c$.
The coefficient of $T$ in this commutator, expressed in the frame
$Z_1,\ldots,Z_m,T$, is $2t_c^*Z_i\psi$. Put
$B=(t_c^*/2)J\nh\psi$. Since $[Z_i,Z_j]=4J_{ij}T$,
\begin{align*}
 [Z_i,B\cdot\nh]
 &=\sum_j (Z_i B_j)Z_j+4(JB)_iT,\\
 4(JB)_i&=2t_c^*(J^2\nh\psi)_i=-2t_c^*Z_i\psi .
\end{align*}
Thus the two central coefficients cancel pointwise, including in
the transition region where the derivatives of $\psi$ occur.

\begin{lemma}\label{cutcost}
The field in \eqref{localH} satisfies
\begin{equation}\label{cost}
 |\nh A(\xi)|+|\Div X_H(\xi)|
 \le C\left(1+\frac{r(\xi,c)^2}{w^2}\right),
 \qquad \|\nh A\|_\infty\le Cw^{-2}.
\end{equation}
For some fixed $0<\lambda_*<1/8$ depending only on the geometry,
if $0<r(\xi,\eta)<\lambda_*w$, then
\begin{equation}\label{near}
 |\mathcal V_{X_H}(\xi,\eta)|\le
 C\left(1+\frac{r(\xi,c)^2}{w^2}\right).
\end{equation}
All constants are uniform for $c\in B_6$.
\end{lemma}

\begin{proof}
\leavevmode\pdfbookmark[3]{Bounds for the localized contact field}{proof-cutcost}%
\emph{Step 1. Derivatives of the cutoff.}
The degrees of $Z_i$ and $T$ under dilations are one and two,
respectively. Applying them to $\rho(\delta_R\xi)=R\rho(\xi)$ yields
\begin{align*}
 (Z_i\rho)(\delta_R\xi)&=(Z_i\rho)(\xi),\\
 (Z_i Z_j\rho)(\delta_R\xi)&=R^{-1}(Z_i Z_j\rho)(\xi),\\
 (T\rho)(\delta_R\xi)&=R^{-1}(T\rho)(\xi).
\end{align*}
The derivatives on the right are bounded on $\{\rho=1\}$.
By writing $\xi=\delta_{\rho(\xi)}(\delta_{1/\rho(\xi)}\xi)$
for $\xi\ne0$ we obtain
\[
 |\nh\rho|\le 1,\qquad |Z_i Z_j\rho|+|T\rho|\le C/\rho .
\]
The first bound uses $|\nh\rho|^2=|z|^2/\rho^2$.
Set $\tau=(\rho-s)/w$. Away from the origin we have
\begin{align*}
 Z_j\psi&=w^{-1}\chi'(\tau) Z_j\rho,\qquad
 T\psi=w^{-1}\chi'(\tau)T\rho,\\
 Z_iZ_j\psi
 &=w^{-2}\chi''(\tau)(Z_i\rho)(Z_j\rho)
    +w^{-1}\chi'(\tau)Z_i Z_j\rho .
\end{align*}
Whenever a derivative of $\chi$ is nonzero,
$\rho>s-w/4>15w/4$. Thus $1/(w\rho)\le4/(15w^2)$ on that set.
All derivatives of $\psi$ vanish near the origin, so globally
\[
 |\nh\psi|\le Cw^{-1},\qquad
 |T\psi|+|\nh^2\psi|\le Cw^{-2},
 \qquad \nh^2\psi=(Z_i Z_j\psi)_{ij}.
\]
The last estimate holds for the ordered derivatives, without
interchanging any two horizontal fields.

\proofstep{Step 2. Derivatives of the localized field}
Let $R_c=r(\xi,c)$ at the point of evaluation. The identity
$R_c^4=|z-z_c|^4+(t_c^*)^2$ gives
\[
 |z-z_c|\le R_c,\qquad |t_c^*|\le R_c^2,\qquad
 |\nh t_c^*|=2|z-z_c|\le 2R_c .
\]
Since $Z_i(z_j-(z_c)_j)=\delta_{ij}$, the explicit formula for $A$
yields
\begin{align*}
 Z_i A_j
 &=\psi\delta_{ij}+(Z_i\psi)(z_j-(z_c)_j)\\
 &\quad+\tfrac12 (Z_i t_c^*)\sum_k J_{jk} Z_k\psi
        +\tfrac12 t_c^*\sum_k J_{jk}Z_i Z_k\psi .
\end{align*}
The four terms are bounded respectively by $1$, $CR_c/w$,
$CR_c/w$ and $CR_c^2/w^2$. Using $2x\le1+x^2$ for $x=R_c/w$ gives
\[
 |\nh A|\le C(1+R_c/w+R_c^2/w^2)
             \le C'(1+R_c^2/w^2).
\]
For the divergence, \eqref{comm} and $Tt_c^*=1$ give
\[
 |\Div X_H|
 =(n+1)|TH|=2(n+1)|\psi+t_c^*T\psi|
 \le C(1+R_c^2/w^2).
\]
All derivatives of the field vanish outside $B_5$. In $B_5$,
$R_c\le\rho(\xi)+\rho(c)<11$. Substituting this in the preceding
bounds and using $w<1$ proves \eqref{cost}.

\proofstep{Step 3. Passing to two nearby points}
Choose $\lambda_*=1/(16(1+C_*))$. In the setting of \eqref{near},
take a horizontal curve $\Gamma$ as in Lemma~\ref{var}, oriented
from $\xi$ to $\eta$. Its length is less than $C_*\lambda_*w<w/8$.
For any point $\zeta$ on this curve,
$r(\xi,\zeta)$ is bounded by the length of the subarc from $\xi$
to $\zeta$. Indeed, $\zeta\mapsto\rho(\xi^{-1}\zeta)$ has horizontal
gradient of norm at most one off $\xi$ by left invariance. Integrate
this bound from the last visit to $\xi$, taking the initial limit by
continuity. Consequently
\[
 r(\zeta,c)\le r(\zeta,\xi)+r(\xi,c)<w/8+r(\xi,c).
\]
Applying \eqref{cost} along $\Gamma$ gives
\[
 D_\Gamma\le C\left(1+\frac{(w/8+r(\xi,c))^2}{w^2}\right)
 \le C'\left(1+\frac{r(\xi,c)^2}{w^2}\right).
\]
The estimate $|\mathcal V_{X_H}|\le C D_\Gamma$ in Lemma~\ref{var}
now proves \eqref{near}. For arbitrary distinct points the same
lemma gives the global bound $|\mathcal V_{X_H}|\le Cw^{-2}$,
since $D_\Gamma\le\|\nh A\|_\infty$ for every such curve.
\end{proof}

\subsection{Estimating the interaction on the transition annulus}
\begin{proposition}[Annular estimates]\label{shell}
Let $p\ge q>0$, $pq>1$ and $d>0$. Assume the strict subcriticality
condition \eqref{sub}, equivalently $\sigma>0$. There exist $C>0$
and an integer $N\ge1$, independent of the solution, such that
for every $0<w<1/4$ and $4w<s\le4$,
\begin{equation}\label{ordinary}
 \E(B_{s-w})\le Cw^{-2}\E(S_w)+Cw^{-N}.
\end{equation}
Suppose further that $0<w<\delta<1/4$, $4\delta<s\le4$, and
$S_w$ contains no two points $\xi_1,\xi_2$ satisfying
\begin{equation}\label{separation}
 M(\xi_1),M(\xi_2)>w^{-2},\qquad r(\xi_1,\xi_2)>3\delta .
\end{equation}
Then, with constants independent also of $\delta$,
\begin{equation}\label{twoball}
 \boxed{\displaystyle
 \E(B_{s-w})\le C(\delta/w)^2\E(S_w)+Cw^{-N}.}
\end{equation}
\end{proposition}

\begin{proof}
\leavevmode\pdfbookmark[3]{Annular estimates and choice of center}{proof-shell}%
\emph{Step 1. Partition of the pairs.}
Fix any $c\in B_6$ for the moment and use $X=X_H$ from
\eqref{localH}. Define
\begin{align*}
 U&=B_{s-w/4},\qquad W=B_{s+w/4},\qquad D=B_{s-w},\\
 \mathcal N&=\{(\xi,\eta): r(\xi,\eta)<\lambda_*w\},\\
 \mathcal P&=\mathcal N\cap(U\times U),\\
 \mathcal A&=\mathcal N\setminus
       \big((U\times U)\cup(W^c\times W^c)\big).
\end{align*}
We may ignore the diagonal, the boundaries of the balls and the
level set $r(\xi,\eta)=\lambda_* w$. They have product Lebesgue
measure zero by the ball volume formula and Fubini's theorem.
The measure $\mu$ has a density with respect to this product measure.

For pairs in $\mathcal P$ both points have neighborhoods on which
$X=\Z_c$. Thus $\mathcal V_X=Q(a+b)-m=\gamma$ by Remark~\ref{pure}.
On $W^c\times W^c$ both values of the field and its divergence vanish,
so $\mathcal V_X=0$. For $(\xi,\eta)\in\mathcal A$ set
$\rho_-=\min\{\rho(\xi),\rho(\eta)\}$ and
$\rho_+=\max\{\rho(\xi),\rho(\eta)\}$. At least one point lies
outside $U$ and at least one lies in $W$. Hence
\[
 \rho_+\ge s-w/4,\qquad \rho_-<s+w/4,\qquad
 0\le\rho_+-\rho_-\le r(\xi,\eta)<w/8 .
\]
In particular $\rho_->s-3w/8$ and $\rho_+<s+3w/8$. This proves
\[
 \mathcal A\subset\mathcal N\cap(S_{w/2}\times S_{w/2}).
\]
Splitting \eqref{interaction} over these disjoint regions yields
\[
 \gamma\mu(\mathcal P)
   =-\iint_{\mathcal A}\mathcal V_X\dd\mu
    -\iint_{\mathcal N^c}\mathcal V_X\dd\mu .
\]

\proofstep{Step 2. Pairs separated by at least $\lambda_*w$}
Set $\mathcal L=(B_5\times\HH)\cup(\HH\times B_5)$. The integrand
vanishes off $\mathcal L$. The part of $\mathcal N^c$ with
$\xi\in B_5$ satisfies, by the first estimate of \eqref{tails},
\begin{align*}
 \mu(\mathcal N^c\cap(B_5\times\HH))
 &=\int_{B_5} f(\xi)
    \left(\int_{r(\xi,\eta)\ge\lambda_*w}
                  K(\xi,\eta)g(\eta)\dd\eta\right)\dd\xi\\
 &\le C(\lambda_*w)^{-\alpha}\int_{B_5}f .
\end{align*}
For the other part, kernel symmetry and the second estimate of
\eqref{tails} give
\begin{align*}
 \mu(\mathcal N^c\cap(\HH\times B_5))
 &=\int_{B_5} g(\eta)
    \left(\int_{r(\xi,\eta)\ge\lambda_*w}
                  K(\eta,\xi)f(\xi)\dd\xi\right)\dd\eta\\
 &\le C(\lambda_*w)^{-\beta}\int_{B_5}g .
\end{align*}
Since $\lambda_*$ is fixed, \eqref{caps} implies
\begin{align}
 \mu(\mathcal N^c\cap\mathcal L)
 &\le Cw^{-\alpha}\int_{B_5}f
       +Cw^{-\beta}\int_{B_5}g \notag\\
 &\le C\big(w^{-\alpha}5^{m-\beta}
            +w^{-\beta}5^{m-\alpha}\big)
 \le C'w^{-\alpha} .\label{far}
\end{align}
The last inequality uses $\beta\le\alpha$ and $w<1$. Combining
\eqref{far} with the global estimate following \eqref{near}, we obtain
\[
 \left|\iint_{\mathcal N^c}\mathcal V_X\dd\mu\right|
 \le Cw^{-2}\mu(\mathcal N^c\cap\mathcal L)
 \le C'w^{-\alpha-2}.
\]
This argument only uses the mass of separated pairs with an endpoint
in $B_5$. No estimate for the total mass of $\mu$ is required.

\proofstep{Step 3. Recovering the energy of the interior ball}
If $(\xi,\eta)\in\mathcal N$ with $\xi\in D$, then
\[
 \rho(\eta)\le\rho(\xi)+r(\xi,\eta)
       <s-w+w/8=s-7w/8<s-w/4.
\]
Therefore both points lie in $U$. This implication also holds if
$\eta\in D$ by the symmetry of the distance. Since $D\subset B_5$,
the indicator functions satisfy
\[
 (\ind_D(\xi)+\ind_D(\eta))\ind_{\mathcal N}
    \le2\ind_{\mathcal P},\qquad
 (\ind_D(\xi)+\ind_D(\eta))\ind_{\mathcal N^c}
    \le2\ind_{\mathcal N^c\cap\mathcal L}.
\]
In particular, by the two marginals in \eqref{marg},
\begin{align*}
 \E(D)
 &=\int_D u^{q+1}+\int_D v^{p+1}\\
 &=\iint(\ind_D(\xi)+\ind_D(\eta))\dd\mu\\
 &\le2\mu(\mathcal P)+2\mu(\mathcal N^c\cap\mathcal L).
\end{align*}
The factor two allows both endpoints to lie in $D$. Inserting
\eqref{far} gives
\begin{equation}\label{inside}
 2\mu(\mathcal N\cap(U\times U))\ge\E(B_{s-w})-Cw^{-\alpha}.
\end{equation}
By \eqref{sub}, $\gamma/2=\sigma/(Q+\sigma)>0$.
Multiplying \eqref{inside} by this factor and using Step~1 together
with the bound for the separated pairs in Step~2 gives
\begin{align*}
 \frac\gamma2\E(B_{s-w})
 &\le\gamma\mu(\mathcal P)+C\gamma w^{-\alpha}\\
 &\le\iint_{\mathcal A}|\mathcal V_X|\dd\mu
     +Cw^{-\alpha-2}+C\gamma w^{-\alpha}.
\end{align*}
Since $0<\gamma<2$ and $w<1$, the last term is at most
$2Cw^{-\alpha-2}$. Using
$\mathcal A\subset\mathcal N\cap(S_{w/2}\times S_{w/2})$, we obtain
\begin{equation}\label{anncore}
 \frac{\gamma}{2}\E(B_{s-w})
 \le \iint_{\mathcal N\cap(S_{w/2}\times S_{w/2})}
             |\mathcal V_X|\dd\mu +Cw^{-\alpha-2}.
\end{equation}

\proofstep{Step 4. The estimate for an arbitrary annulus}
Write $\mathcal S=\mathcal N\cap(S_{w/2}\times S_{w/2})$.
By the global bound on $\mathcal V_X$, positivity of $\mu$
and its first marginal,
\begin{align*}
 \iint_{\mathcal S}|\mathcal V_X|\dd\mu
 &\le Cw^{-2}\mu(S_{w/2}\times\HH)
 =Cw^{-2}\int_{S_{w/2}}u^{q+1}\\
 &\le Cw^{-2}\E(S_w).
\end{align*}
Substitution in \eqref{anncore} and division by $\gamma/2$ give
\eqref{ordinary} for every integer $N\ge\alpha+2$. The constant
may depend on the fixed exponents through $\gamma^{-1}$.

\proofstep{Step 5. Choice of center when the pair is absent}
Suppose that no two points satisfy \eqref{separation} in $S_w$.
Define
\[
 L_w=\{\xi\in S_w:M(\xi)>w^{-2}\}.
\]
If $L_w\ne\varnothing$, choose $c\in L_w$. This is permissible
because $\rho(c)<s+w<5$. For every $\xi\in L_w$ we have
$r(\xi,c)\le3\delta$, since otherwise the pair $(\xi,c)$
would satisfy \eqref{separation}. If $L_w=\varnothing$, take $c=0$.
In either case,
\[
 L_w\subset\overline B_{3\delta}(c)\subset B_{4\delta}(c).
\]
The cutoff $\psi$ and all regions in Steps~1--4 are independent of
$c$, and \eqref{anncore} holds for this choice with the same constants.

Split $\mathcal S$ into $\mathcal S_1=\mathcal S\cap
(B_{4\delta}(c)\times\HH)$ and
$\mathcal S_2=\mathcal S\setminus\mathcal S_1$.
For pairs in $\mathcal S_1$ the bound \eqref{near} and the
inequality $w<\delta$ give
\[
 |\mathcal V_X|\le C(1+16\delta^2/w^2)
                \le17C(\delta/w)^2 .
\]
Consequently
\[
 \iint_{\mathcal S_1}|\mathcal V_X|\dd\mu
 \le C(\delta/w)^2\int_{S_{w/2}}u^{q+1}
 \le C(\delta/w)^2\E(S_w).
\]

For pairs in $\mathcal S_2$ the first endpoint belongs to
$S_{w/2}\setminus B_{4\delta}(c)$, where $M(\xi)\le w^{-2}$.
Since $u^{1/\alpha}\le M$ and $\alpha(q+1)=Q+\sigma$ by
\eqref{powers}, we have
\[
 u(\xi)^{q+1}
 =\big(u(\xi)^{1/\alpha}\big)^{\alpha(q+1)}
 \le M(\xi)^{Q+\sigma}\le w^{-2(Q+\sigma)}.
\]
The global bound on $\mathcal V_X$ and the first marginal yield
\begin{align*}
 \iint_{\mathcal S_2}|\mathcal V_X|\dd\mu
 &\le Cw^{-2}\int_{S_{w/2}\setminus B_{4\delta}(c)}u^{q+1}\\
 &\le Cw^{-2-2(Q+\sigma)}|B_5|
 \le C'w^{-2-2(Q+\sigma)}.
\end{align*}
Here it suffices to know that the first endpoint is below the
threshold. Integration over the second endpoint is accounted for
exactly by the marginal.

Adding these bounds in \eqref{anncore} gives
\[
 \frac{\gamma}{2}\E(B_{s-w})
 \le C(\delta/w)^2\E(S_w)
      + C w^{-2-2(Q+\sigma)}+C w^{-\alpha-2}.
\]
Dividing by $\gamma/2>0$ gives
\[
 \E(B_{s-w})\le
 \frac{2C}{\gamma}\left[
   (\delta/w)^2\E(S_w)+w^{-2-2(Q+\sigma)}+w^{-\alpha-2}
 \right].
\]
Fix an integer $N>2+2(Q+\sigma)+\alpha$. Since $w<1$, both
$w^{-2-2(Q+\sigma)}$ and $w^{-\alpha-2}$ are at most $w^{-N}$.
Increasing the constant to cover Step~4
proves \eqref{ordinary} and \eqref{twoball} with the same $C$ and $N$.
For fixed $n,p,q$ and $\chi$ these constants are independent of the
solution, the center $c$ and the parameters $s,w,\delta$. The factor
$2/\gamma$ need not stay bounded as $\sigma\downarrow0$.
\end{proof}

To see the gain, put $w=\eps\delta$ with $0<\eps<1$. The coefficient
of the annular energy in \eqref{ordinary} is
$C\eps^{-2}\delta^{-2}$, while under the hypothesis of
\eqref{twoball} it is $C\eps^{-2}$. More precisely, if
$\E(B_{s-w})\ge 2Cw^{-N}$ and the separated pair is absent, then
\[
 C\eps^{-2}\E(S_w)
 \ge\E(B_{s-w})-Cw^{-N}
 \ge\tfrac12\E(B_{s-w}).
\]
Thus each such annulus carries at least the fraction
$\eps^2/(2C)$ of the enclosed energy, independently of $\delta$.
This is the quantitative fact used to count discarded intervals
in Section~\ref{sec:packing}.

\section{Source normalization and the strict range}\label{sec:selection}
Assume throughout this section that $0<d\le1$, $p\ge q$, and
$\sigma>0$. The two exponents $d$ and $\sigma$ play different roles.
The function $g$ has a uniform upper mass bound on every ball by
\eqref{caps}. We shall obtain a corresponding lower bound on a
selected family of balls. The positivity of $\sigma$ will allow us to
detect large values of $M$ by measuring the energy on these balls.

\subsection{Selection at a high point}
For a given solution define
\begin{equation}\label{regular}
 \reg=\{y:\ \sup_{B_{1/M(y)}(y)} M\le2M(y)\}.
\end{equation}
Here $1/M(y)$ is the radius that normalizes the value of $M$ at $y$
to one. To check that the selection rule is independent of the
coordinates, let $\Phi(\xi)=c\delta_R\xi$ and denote the set in
\eqref{regular} for $M_{c,R}$ by $\reg_{c,R}$. Since
$r(\Phi(\xi),\Phi(\eta))=Rr(\xi,\eta)$ and
$M_{c,R}(\xi)=R M(\Phi(\xi))$, we have
\begin{align*}
 \Phi(B_{1/M_{c,R}(\xi)}(\xi))
   &=B_{R/M_{c,R}(\xi)}(\Phi(\xi))
     =B_{1/M(\Phi(\xi))}(\Phi(\xi)),\\
 \frac{\displaystyle\sup_{B_{1/M_{c,R}(\xi)}(\xi)}M_{c,R}}
      {M_{c,R}(\xi)}
   &=\frac{\displaystyle\sup_{B_{1/M(\Phi(\xi))}(\Phi(\xi))}M}
           {M(\Phi(\xi))}.
\end{align*}
Thus $\xi\in\reg_{c,R}$ if and only if $\Phi(\xi)\in\reg$.

\begin{lemma}\label{high}
For every $x$ there is $y\in\reg$ with
$r(x,y)<2/M(x)$ and $M(y)\ge M(x)$. Moreover,
\begin{align}
 M(x)\ge H>0 &\quad\Longrightarrow\quad
        \E(B_{1/H}(x))\ge cH^\sigma, \label{highenergy}\\
 y\in\reg,\quad A=M(y)&\quad\Longrightarrow\quad
        \int_{B_{1/A}(y)}g\ge c A^{-d}. \label{highmass}
\end{align}
The constants in these two lower bounds are independent of the solution.
\end{lemma}

\begin{proof}
\leavevmode\pdfbookmark[3]{Doubling and estimates at a high point}{proof-high}%
\emph{Step 1. Selection by successive doubling.}
We use the doubling argument of \cite{pqs} at two different radii.
Fix $0<\lambda\le1$ and set $x_0=x$. Given $x_i$, stop if
$\sup_{B_{\lambda/M(x_i)}(x_i)}M\le2M(x_i)$. Otherwise there is a
point $x_{i+1}$ with
\[
 r(x_i,x_{i+1})<\frac{\lambda}{M(x_i)},\qquad
 M(x_{i+1})>2M(x_i).
\]
If $x_k$ has been selected, then $M(x_i)\ge2^i M(x)$ for
$0\le i\le k$. For $k\ge1$ the triangle inequality gives
\[
 r(x,x_k)\le\sum_{i=0}^{k-1}r(x_i,x_{i+1})
 <\frac{\lambda}{M(x)}\sum_{i=0}^{k-1}2^{-i}
 =\frac{2\lambda}{M(x)}(1-2^{-k}).
\]
The closed ball of radius $2\lambda/M(x)$ about $x$ is compact,
since it is the left translate of a closed bounded set in Euclidean
coordinates. Continuity bounds $M$ on this compact set.
An infinite sequence would violate that bound, so the procedure
ends at a point $y$ satisfying
\[
 A:=M(y)\ge M(x),\qquad r(x,y)<2\lambda/M(x),\qquad
 \sup_{B_{\lambda/A}(y)}M\le2A.
\]
Taking $\lambda=1$ proves the first assertion.

\proofstep{Step 2. Local bounds after scaling}
For either $\lambda=1/4$ or $\lambda=1$ the point obtained above
satisfies $\sup_{B_{1/(4A)}(y)}M\le2A$. This last estimate also
holds for any given $y\in\reg$, with $A=M(y)$. For such a point use
the rescaling
\[
 U(\xi)=A^{-\alpha}u(y\delta_{1/A}\xi),\qquad
 V(\xi)=A^{-\beta}v(y\delta_{1/A}\xi),\qquad
 \widetilde M=U^{1/\alpha}+V^{1/\beta}.
\]
Formula \eqref{scaling} shows that $\widetilde M(0)=1$ and
$\sup_{B_{1/4}}\widetilde M\le2$. Consequently, on $B_{1/4}$,
\begin{align*}
 0<U\le2^\alpha,\qquad &0<V\le2^\beta,\\
 0<U^q\le 2^{q\alpha}=2^{\beta+2},\qquad
 &0<V^p\le 2^{p\beta}=2^{\alpha+2}.
\end{align*}
At the origin either $U(0)^{1/\alpha}\ge1/2$ or
$V(0)^{1/\beta}\ge1/2$. Thus one of $U(0)$ and $V(0)$ is at least
$a_0:=\min\{2^{-\alpha},2^{-\beta}\}>0$.

\proofstep{Step 3. Uniform horizontal gradient bounds}
Let $(W,h)$ denote either $(U,V^p)$ or $(V,U^q)$. In both cases
$W=Kh$ by \eqref{pot}. Set $D_0=\max\{2^{\beta+2},2^{\alpha+2}\}$
and $s=r(\xi,\eta)$. For $\xi\in B_{1/8}$ and $s<1/8$ we have
$\rho(\eta)\le\rho(\xi)+s<1/4$, so $h(\eta)\le D_0$.
Left invariance and $|\nh\rho|\le1$ give
\[
 |\nabla_{H,\xi}K|
   =m c_n s^{-m-1}|\nabla_{H,\xi}s|
   \le m c_n s^{1-Q}=\frac{m}{s}K .
\]
Write $V_Q=|B_1|$. The volume of the ball of radius $s$ is
$V_Qs^Q$, so the integral of any nonnegative radial function
$\varphi(s)$ over $s<b$ is $QV_Q\int_0^b\varphi(t)t^{Q-1}\dd t$.
For $0<b\le1/8$, this yields
\begin{align*}
 \int_{s<b} K h(\eta)\dd\eta
   &\le c_n D_0 QV_Q \int_0^b t^{Q-1-m}\dd t
       =\tfrac12 c_nD_0 QV_Q b^2,\\
 \int_{s<b} |\nabla_{H,\xi}K|h(\eta)\dd\eta
   &\le m c_n D_0 QV_Q \int_0^b t^{1-Q}t^{Q-1}\dd t
       =m c_nD_0 QV_Q b.
\end{align*}
On $s\ge1/8$, the gradient bound and positivity imply
\[
 \int_{s\ge1/8} |\nabla_{H,\xi}K|h(\eta)\dd\eta
 \le 8m\int K(\xi,\eta)h(\eta)\dd\eta
 =8m W(\xi)\le8m\max\{2^\alpha,2^\beta\},
\]
where we have used the full potential of $h$.

We justify the derivative formula at the singularity. Let
$\chi_0\in C^\infty([0,\infty))$ take values in $[0,1]$, with
$\chi_0=0$ on $[0,1]$ and $\chi_0=1$ on $[2,\infty)$. For
$0<e<1/16$, put
\[
 K_e(\xi,\eta)=K(\xi,\eta)\chi_0(s/e),\qquad
 W_e(\xi)=\int K_e(\xi,\eta)h(\eta)\dd\eta,
\]
where $K_e$ is extended by zero at $\xi=\eta$. For fixed $e$ the
kernel and its horizontal derivatives are bounded on compact sets.
For $\rho(\eta)\ge1$ and $\xi\in B_{1/8}$, we have
$s\ge\rho(\eta)-1/8\ge(7/8)\rho(\eta)$, and $\chi_0(s/e)=1$.
Thus $K_e$ and its horizontal derivatives are bounded there by
$C K(0,\eta)$, integrable against $h$ by \eqref{pot}.
Taking difference quotients along the integral curves of $Z_i$
therefore gives
\[
 \nh W_e=\int \chi_0(s/e)\nabla_{H,\xi}K\, h(\eta)\dd\eta
 +\int_{e<s<2e}\frac{\chi_0'(s/e)}{e}K
                 \nabla_{H,\xi}s\,h(\eta)\dd\eta .
\]
The two radial integral estimates with $b=2e$ imply, uniformly
for $\xi\in B_{1/8}$,
\begin{align*}
 |W_e-W|&\le C(2e)^2,\\
 \left|\nh W_e-\int\nabla_{H,\xi}K\,h(\eta)\dd\eta\right|
 &\le C(2e)+C e^{-1}\|\chi_0'\|_\infty(2e)^2\le C'e .
\end{align*}
On each short integral curve of $Z_i$ contained in $B_{1/8}$,
integrate $Z_i W_e$ between its endpoints. Uniform convergence
allows passage to the limit on both sides. The integrand in the
limit is continuous as a uniform limit of continuous functions.
Differentiating along the curve gives the asserted formula for
$Z_iW$. In particular we may take
\[
 L_0=1+\tfrac18 m c_nD_0 QV_Q+8m\max\{2^\alpha,2^\beta\}
 \quad\text{so that}\quad
 \max\{|\nh U|,|\nh V|\}\le L_0 \quad\text{on }B_{1/8}.
\]

\proofstep{Step 4. Lower bounds on a ball of fixed radius}
Take
\[
 r_0=\min\left\{\frac{1}{16C_*},\frac{a_0}{2C_*L_0}\right\}.
\]
For $\xi\in B_{r_0}$ join $0$ to $\xi$ by a horizontal curve of
length at most $C_*\rho(\xi)<C_*r_0$. Every point of this curve
has distance to $0$ bounded by the length already traversed, so
the entire curve lies in $B_{1/8}$. Along an arc length
parametrization its velocity is $\sum_i b_i Z_i$ with
$\sum_i b_i^2=1$ almost everywhere. The derivative of $W$ along
the curve has modulus at most $|\nh W|$ by Cauchy--Schwarz.
Integrating this inequality gives
\[
 |W(\xi)-W(0)|\le L_0 C_*r_0\le a_0/2.
\]
Choosing the same component as at the end of Step 2, we obtain
either $U\ge a_0/2$ everywhere on $B_{r_0}$ or
$V\ge a_0/2$ everywhere on $B_{r_0}$. In particular,
\[
 \int_{B_{r_0}}(U^{q+1}+V^{p+1})
 \ge V_Q r_0^Q\min\{(a_0/2)^{q+1},(a_0/2)^{p+1}\}
 =:c_E>0 .
\]
If it is $U$ that has the lower bound, then for
$\xi,\eta\in B_{r_0}$ one has $r(\xi,\eta)<2r_0$, and hence
\[
 V(\xi)\ge c_n(2r_0)^{-m}\int_{B_{r_0}}U^q
 \ge c_n 2^{-m} V_Q r_0^{Q-m}(a_0/2)^q .
\]
Since $Q-m=2$, in either case
\[
 V\ge b_0:=\min\{a_0/2,c_n 2^{-m}V_Q r_0^2(a_0/2)^q\}
 \quad\text{on } B_{r_0},
\]
and therefore
\[
 \int_{B_1}V^p\ge \int_{B_{r_0}}V^p\ge V_Q r_0^Q b_0^p=:c_g>0 .
\]

\proofstep{Step 5. Return to the original coordinates}
For \eqref{highenergy} start from $M(x)\ge H$ and use
$\lambda=1/4$ in Step 1. Since $A\ge M(x)\ge H$ and $r_0\le1/4$,
\[
 r(x,y)+r_0/A<\frac{1}{2M(x)}+\frac{1}{4A}
 \le\frac{3}{4H}<\frac1H .
\]
Thus $B_{r_0/A}(y)\subset B_{1/H}(x)$. By \eqref{scaling},
\[
 \E(B_{1/H}(x))\ge\E(B_{r_0/A}(y))
 =A^\sigma\int_{B_{r_0}}(U^{q+1}+V^{p+1})
 \ge c_E A^\sigma\ge c_E H^\sigma .
\]
For \eqref{highmass} start at the specified point $y\in\reg$,
without changing the center. Now \eqref{scaling} gives
\[
 \int_{B_{1/A}(y)}g=A^{-d}\int_{B_1}V^p\ge c_g A^{-d}.
 \qedhere
\]
\end{proof}

\subsection{Nearly minimal source mass}
Fix a positive entire solution. For $L$ sufficiently large put
\begin{equation}\label{minmass}
 \kappa(L)=\inf\left\{R^{-d}\int_{B_R(y)}g:
  y\in\reg,\ RM(y)\ge1,\ \rho(y)+R\le L\right\}.
\end{equation}
We call the balls in this class admissible at $L$. To see that
the class is nonempty, select $y_*\in\reg$ by Lemma~\ref{high}
with $x=0$. Take $R_*=1/M(y_*)$ and $L_*=\rho(y_*)+R_*$.
Then $B_{R_*}(y_*)$ is admissible for every $L\ge L_*$.
For any admissible $B_R(y)$, the condition $RM(y)\ge1$ gives
$B_{1/M(y)}(y)\subseteq B_R(y)$. By \eqref{highmass},
\[
 R^{-d}\int_{B_R(y)}g
 \ge R^{-d} c_g M(y)^{-d}
 =c_g(RM(y))^{-d}
 \ge c_g\big(L\max_{\overline B_L}M\big)^{-d}>0.
\]
Here $c_g$ is the constant in the preceding proof.
The last expression is independent of the competing ball for
fixed $L$. If $C_g$ denotes the constant in the first estimate
of \eqref{caps}, the same ratio is bounded above by $C_g$.
It follows that $0<\kappa(L)\le C_g$ for each finite $L\ge L_*$.
The class increases with $L$, so $\kappa(L)$ is nonincreasing and
\[
 \kappa_\infty=\lim_{L\to\infty}\kappa(L)
              =\inf_{L\ge L_*}\kappa(L)\in[0,C_g].
\]

\begin{lemma}\label{normalize}
There is a sequence of translated and dilated solutions, indexed by $j$,
with $0\in\reg_j$, $M_j(0)\to\infty$ and
$b_j=\int_{B_1}g_j\le C$, such that
\begin{equation}\label{comp}
 \int_{B_r(y)}g_j\ge c_* b_j r^d
 \quad\text{if}\quad
 y\in\reg_j,\quad rM_j(y)\ge1,\quad \rho(y)+r\le1 .
\end{equation}
Here $c_*>0$ is independent of $j$. If $\kappa_\infty>0$ then
$\inf_j b_j>0$.
\end{lemma}

\begin{proof}
\leavevmode\pdfbookmark[3]{The normalized mass infimum}{proof-normalize}%
\emph{Step 1. Choice of the balls in the original coordinates.}
We choose $L_j\to\infty$ and balls $B_{R_j}(y_j)$ admissible at $L_j$.
Write $b_j=R_j^{-d}\int_{B_{R_j}(y_j)}g$.

If $\kappa_\infty=0$, take $L_j=L_*+j$. Since $\kappa(L_j)>0$,
the definition of the infimum gives an admissible ball for which
\[
 \kappa(L_j)\le b_j<\kappa(L_j)+\kappa(L_j)=2\kappa(L_j).
\]
In particular $b_j\to0$. The lower bound preceding this lemma gives
\[
 c_g(R_j M(y_j))^{-d}\le b_j,\qquad
 R_j M(y_j)\ge(c_g/b_j)^{1/d}\longrightarrow\infty.
\]
Here we used $d>0$. Moreover, $\kappa(L_j)\ge b_j/2$.

If $\kappa_\infty>0$, take $y_j=y_*$, $R_j=R_*+j$ and
$L_j=\rho(y_*)+R_j$. Then $R_j M(y_j)=1+j M(y_*)\to\infty$.
Admissibility and \eqref{caps} imply
\[
 0<\kappa_\infty\le\kappa(L_j)\le b_j\le C_g,\qquad
 \kappa(L_j)\ge\kappa_\infty\ge(\kappa_\infty/C_g)b_j.
\]
In this case the comparison constant can depend on the original
solution through $\kappa_\infty$.

\proofstep{Step 2. Transferring the infimum to subballs}
Let $\Phi_j(\xi)=y_j\delta_{R_j}\xi$ and set
$(u_j,v_j)=(u_{y_j,R_j},v_{y_j,R_j})$. The symbols
$g_j,M_j,\E_j$ and $\reg_j$ refer to this solution.
Since $\Phi_j(0)=y_j\in\reg$, the invariance of \eqref{regular}
gives $0\in\reg_j$. By \eqref{scaling},
\[
 M_j(0)=R_jM(y_j)\longrightarrow\infty,\qquad
 \int_{B_1}g_j=R_j^{-d}\int_{B_{R_j}(y_j)}g=b_j.
\]
Consider any $y,r$ satisfying the conditions in \eqref{comp}.
Put $z=\Phi_j(y)$ and $s=R_jr$. Then
$\Phi_j(B_r(y))=B_s(z)$ and $z\in\reg$.
For the other two requirements in \eqref{minmass} we compute
\begin{align*}
 s M(z)&=R_jr M(\Phi_j(y))=rM_j(y)\ge1,\\
 \rho(z)+s&=\rho(y_j\delta_{R_j}y)+R_jr\\
 &\le\rho(y_j)+R_j\rho(y)+R_jr
 \le\rho(y_j)+R_j\le L_j .
\end{align*}
Thus $B_s(z)$ is admissible at the very same $L_j$. Applying the
infimum to this ball before returning to the normalized coordinates,
we get
\[
 \int_{B_r(y)}g_j
 =R_j^{-d}\int_{B_s(z)}g
 \ge R_j^{-d}\kappa(L_j)s^d=\kappa(L_j)r^d .
\]
The inequalities from Step 1 now give \eqref{comp} with $c_*=1/2$
if $\kappa_\infty=0$ and $c_*=\kappa_\infty/C_g$ otherwise.
The stronger bound with the coefficient $\kappa(L_j)$ will be
used in Section~\ref{sec:tree}.
\end{proof}

\begin{proposition}\label{strict}
If $0<d<1$ then no positive solution exists. If $d=1$ then a
positive solution would have $\kappa_\infty=0$.
\end{proposition}

\begin{proof}
\leavevmode\pdfbookmark[3]{The strict range and the dyadic sum}{proof-strict}%
Assume that a positive solution exists and use Lemma~\ref{normalize}.
We shall first construct disjoint balls at a fixed radius. The index
$j$ of the normalized solution may depend on that radius.

\emph{Step 1. Large values in separated annuli.}
Given any fixed $\rho_0>0$, choose $j$ large enough that
$1/M_j(0)<\rho_0$. Applying \eqref{highenergy} with $H=M_j(0)$
gives
\[
 \E_j(B_{\rho_0})\ge \E_j(B_{1/M_j(0)})
 \ge c_E M_j(0)^\sigma\longrightarrow\infty .
\]
Fix $0<r\le1/100$ and put
\[
 K_r=1+\left\lfloor\frac{1}{40r}\right\rfloor,\qquad
 s_\ell=\tfrac14+10r(\ell-1),\qquad 1\le\ell\le K_r .
\]
Then $1/(40r)\le K_r\le 1+1/(40r)$ and
$1/4\le s_\ell\le1/4+10r/(40r)=1/2$.
In particular $4r<s_\ell$ and $s_\ell-r>1/8$. With
$S_\ell=S_r(s_\ell)$, inequality \eqref{ordinary} gives
\begin{align*}
 \E_j(B_{1/8})&\le \E_j(B_{s_\ell-r})
              \le C r^{-2}\E_j(S_\ell)+C r^{-N},\\
 \min_{1\le\ell\le K_r}\E_j(S_\ell)
 &\ge C^{-1}r^2\big(\E_j(B_{1/8})-Cr^{-N}\big)
 \longrightarrow\infty .
\end{align*}
The error is fixed while $j\to\infty$. By \eqref{powers},
\[
 \en_j=(u_j^{1/\alpha})^{Q+\sigma}
       +(v_j^{1/\beta})^{Q+\sigma}\le2M_j^{Q+\sigma}.
\]
If $M_j\le4/r$ throughout any $S_\ell\subset B_1$, its energy
would be at most $2V_Q(4/r)^{Q+\sigma}$. There is therefore
an index $j(r)$ such that for every $j\ge j(r)$ each annulus
contains $x_\ell$ with $M_j(x_\ell)>4/r$.

\proofstep{Step 2. Disjointness and the count at one scale}
Lemma~\ref{high} gives $y_\ell\in\reg_j$ with
\[
 r(x_\ell,y_\ell)<2/M_j(x_\ell)<r/2,\qquad
 rM_j(y_\ell)\ge rM_j(x_\ell)>4.
\]
The reverse triangle inequality implies
\[
 |\rho(y_\ell)-s_\ell|
 \le r(x_\ell,y_\ell)+|\rho(x_\ell)-s_\ell|<3r/2.
\]
It follows that $\rho(y_\ell)+r<1/2+5r/2<1$.
For $\ell\ne h$ the separation of the $s_\ell$ yields
\[
 r(y_\ell,y_h)\ge|\rho(y_\ell)-\rho(y_h)|
 > |s_\ell-s_h|-3r\ge7r>2r.
\]
Thus the balls $D_\ell=B_r(y_\ell)$ are pairwise disjoint and
all satisfy \eqref{comp}. Write $U_{j,r}=\bigcup_{\ell=1}^{K_r}D_\ell$.
Their volumes and masses add, so
\begin{align*}
 |U_{j,r}|&=K_rV_Qr^Q\ge (V_Q/40)r^{Q-1},\\
 b_j&=\int_{B_1}g_j\ge\sum_{\ell=1}^{K_r}\int_{D_\ell}g_j
       \ge c_*K_r b_j r^d\ge(c_*/40)b_jr^{d-1}.
\end{align*}
In particular, with $c=\min\{V_Q,c_*\}/40$,
\begin{equation}\label{many}
 |U_{j,r}|\ge c r^{Q-1},\qquad
 b_j\ge c_* K_r b_j r^d\ge c b_j r^{d-1}.
\end{equation}
For each $r$ the factor $b_j$ is strictly positive. After division
we obtain $1\ge(c_*/40)r^{d-1}$, which no longer depends on $j$.
If $d<1$, the right side tends to infinity as $r\downarrow0$.
This proves the assertion for the strict range.

\proofstep{Step 3. A pointwise lower bound at $d=1$}
Suppose now that $d=1$ and $\kappa_\infty>0$.
By Lemma~\ref{normalize}, $b_j\ge \kappa_\infty$ and every
selected ball has $\int_{D_\ell}g_j\ge c_*\kappa_\infty r$.
For $\xi,\eta\in D_\ell$ we have $r(\xi,\eta)<2r$.
Restricting both potential integrals to $D_\ell$ gives, for each
$\xi\in D_\ell$,
\begin{align*}
 u_j(\xi)&\ge c_n(2r)^{-m}\int_{D_\ell}g_j
 \ge a_1 r^{1-m}=a_1 r^{-\alpha},\\
 v_j(\xi)&\ge c_n(2r)^{-m}\int_{D_\ell}u_j^q
 \ge c_n2^{-m}r^{-m} V_Q r^Q a_1^q r^{-q\alpha}
 =a_2 r^{-\beta}.
\end{align*}
Here $a_1=c_n2^{-m}c_*\kappa_\infty$,
$a_2=c_n2^{-m}V_Q a_1^q$,
$\alpha=m-1$ and $Q-m-q\alpha=2-(\beta+2)=-\beta$.
Since $p\beta=\alpha+2=m+1=Q-1$, we obtain
\[
 g_j(\xi)=v_j(\xi)^p\ge a_2^p r^{-p\beta}
 =c_0 r^{1-Q}\qquad(\xi\in U_{j,r}),
 \qquad c_0=a_2^p>0.
\]
The same $c_0$ works for every $r$ and every $j\ge j(r)$.

\proofstep{Step 4. Summation over scales}
Fix $r_*=1/100$ and an arbitrary integer $k\ge1$. First choose
$r_i=2^{-i}r_*$ for $1\le i\le k$, then choose a single index
$j\ge\max_{1\le i\le k}j(r_i)$. For this one solution,
\[
 U_{j,r_i}\subset B_1\cap\{g_j\ge c_0 r_i^{1-Q}\}
 \qquad(1\le i\le k).
\]
These sets may overlap. To control the overlap, let
$t\ge0$, $w_i=r_i^{1-Q}$ and $D=2^{Q-1}>1$.
Then $w_{i+1}=Dw_i$. If $t<c_0w_1$ all indicators below vanish.
Otherwise let $h$ be the largest $i\le k$ with $c_0w_i\le t$.
Then
\[
 \sum_{i=1}^k w_i\ind_{\{t\ge c_0w_i\}}
 =\sum_{i=1}^h w_i
 =w_h\sum_{\ell=0}^{h-1}D^{-\ell}
 =w_h\frac{1-D^{-h}}{1-D^{-1}}
 \le \frac{t}{c_0(1-D^{-1})}.
\]
Taking $t=g_j(\xi)$ and integrating over $B_1$, we deduce
\begin{align*}
 \frac{V_Q}{40}k
 &\le \sum_{i=1}^k w_i|U_{j,r_i}|
 =\int_{B_1}\sum_{i=1}^k w_i\ind_{U_{j,r_i}}(\xi)\dd\xi\\
 &\le\int_{B_1}\sum_{i=1}^k w_i\ind_{\{g_j(\xi)\ge c_0w_i\}}\dd\xi
 \le\frac{b_j}{c_0(1-D^{-1})}
 \le\frac{C_g}{c_0(1-D^{-1})}.
\end{align*}
The right side is independent of $k$ even though the chosen
$j$ can grow with $k$. Taking $k$ larger than
$40 C_g/(V_Qc_0(1-D^{-1}))$ gives the contradiction.
This proves $\kappa_\infty=0$ when $d=1$.
\end{proof}

\section{Energy growth at the endpoint}\label{sec:tree}

We retain $p\ge q>0$, $pq>1$ and the strict subcriticality
condition \eqref{sub}. We now consider the endpoint $d=1$.
Substituting $d=1$ into $d=m-\alpha$ gives $\alpha=m-1$, so that
$\sigma=\alpha+\beta-m=\beta-1$. Thus \eqref{sub} gives
$\beta=1+\sigma>1$. In this case the first estimate of
\eqref{caps} takes the form
\begin{equation}\label{endpar}
 \alpha=m-1,\qquad \beta=1+\sigma,\qquad
 \int_{B_r(y)}g\le Cr.
\end{equation}
For a fixed small $r$, the number of balls used in \eqref{many}
is of order $1/r$, while the lower bound for their individual masses
is proportional to $r$. Thus the factor $r^{d-1}$ in \eqref{many}
is exactly one. To see how much mass can be accounted for by a
family of disjoint balls, we will keep the coefficient of $r$ in
the lower bound for each ball. We will also need to know how large
the energy must become when this coefficient tends to zero.

\subsection{Choice of the parent ball}

Suppose there exists a positive entire solution, denoted temporarily by
$(u^\circ,v^\circ)$. Put $g^\circ=(v^\circ)^p$ and denote its associated
function and set in \eqref{notation} and \eqref{regular} by $M^\circ$
and $\reg^\circ$. Take $\kappa(L)$ in \eqref{minmass} for this solution.
It is positive for every sufficiently large finite $L$.
Proposition~\ref{strict} implies that
$\kappa(L)\downarrow0$ as $L\to\infty$. Along any sequence of such
$L$ increasing to infinity, abbreviate $\kappa=\kappa(L)$ and put
\begin{equation}\label{epsilon}
 \eps=\kappa^{pq}.
\end{equation}
We restrict to $L$ large enough that $0<\kappa<1$. The positive
quantity $\eps\kappa=\kappa^{pq+1}$ is the accuracy with which we
will approach the infimum. In particular $\eps\kappa/\kappa^{pq}
=\kappa\to0$. This will allow us to use a lower bound of order
$\kappa^{pq}$ from the second equation in Section~\ref{sec:proof}.

By the defining property of an infimum, there exist $a\in\HH$ and $R>0$
depending on $L$ such that
\[
 a\in\reg^\circ,\qquad R M^\circ(a)\ge1,\qquad
 \rho(a)+R\le L
\]
and
\[
 \kappa\le R^{-1}\int_{B_R(a)}g^\circ
          <\kappa+\eps\kappa.
\]
Indeed, if the strict upper bound failed for every admissible ball,
then $\kappa+\eps\kappa$ would be a lower bound strictly larger than
the infimum. Define the change of coordinates
$\Phi(\xi)=a\delta_R\xi$ and the new solution
\[
 u(\xi)=R^\alpha u^\circ(\Phi(\xi)),\qquad
 v(\xi)=R^\beta v^\circ(\Phi(\xi)).
\]
In the remaining argument $u,v,M,\reg,f,g,\E$ refer to this new
solution, with the dependence on $L$ suppressed. We keep the value of
$\kappa$ chosen before this change of coordinates. For any center $y$
and radius $r>0$, the identities
\[
 r(\Phi(\xi),\Phi(y))=Rr(\xi,y),\qquad
 \Phi(B_r(y))=B_{Rr}(\Phi(y)),\qquad M(y)=R M^\circ(\Phi(y))
\]
follow from left invariance and homogeneity. Since
$p\beta=\alpha+2=m+1=Q-1$, changing variables gives
\begin{align*}
 \int_{B_r(y)}g(\xi)\dd\xi
 &= R^{p\beta}\int_{B_r(y)}g^\circ(\Phi(\xi))\dd\xi\\
 &= R^{p\beta-Q}\int_{B_{Rr}(\Phi(y))}g^\circ(\eta)\dd\eta
  = R^{-1}\int_{B_{Rr}(\Phi(y))}g^\circ(\eta)\dd\eta .
\end{align*}
The ball $B_{1/M(y)}(y)$ is mapped onto
$B_{1/M^\circ(\Phi(y))}(\Phi(y))$ because
$R/M(y)=1/M^\circ(\Phi(y))$. Both sides of the inequality in
\eqref{regular} acquire the same factor $R$. Hence
$y\in\reg$ if and only if $\Phi(y)\in\reg^\circ$.

It follows that $0\in\reg$, $M(0)=R M^\circ(a)\ge1$, and the
integral of $g$ over $B_1$ equals the ratio chosen for $B_R(a)$.
Write $c_{\mathrm m}>0$ for the constant in \eqref{highmass}.
The inclusion $B_{1/M(0)}\subset B_1$ and $d=1$ give
\[
 \frac{c_{\mathrm m}}{M(0)}
 \le \int_{B_{1/M(0)}}g
 \le \int_{B_1}g
 \le (1+\eps)\kappa\le 2\kappa.
\]
Multiplying by $M(0)$ and dividing by $2\kappa$ gives
$M(0)\ge c_{\mathrm m}/(2\kappa)$.

Now suppose $y\in\reg$, $rM(y)\ge1$ and $\rho(y)+r\le1$. For the
image ball we have $\Phi(y)\in\reg^\circ$ and
\begin{align*}
 (Rr)M^\circ(\Phi(y))&=rM(y)\ge1,\\
 \rho(\Phi(y))+Rr
 &\le\rho(a)+R\rho(y)+Rr
 \le\rho(a)+R\le L.
\end{align*}
The ball $B_{Rr}(\Phi(y))$ thus belongs to the class defining the
same $\kappa(L)$. The change of variables yields
\[
 \frac1r\int_{B_r(y)}g
   =\frac1{Rr}\int_{B_{Rr}(\Phi(y))}g^\circ\ge\kappa.
\]
In summary, we have proved
\begin{align}
 &0\in\reg,\qquad
  \kappa\le\int_{B_1}g\le(1+\eps)\kappa,\qquad
  M(0)\ge c/\kappa, \label{parent}\\
 &\int_{B_r(y)}g\ge\kappa r\quad
   \text{for } y\in\reg,\quad rM(y)\ge1,\quad \rho(y)+r\le1 .
 \label{child}
\end{align}
In \eqref{child} the coefficient of $\kappa r$ is precisely one.
The factor $1+\eps$ enters only the upper bound for the mass of the
parent. Finally, when $\kappa\le c_{\mathrm m}/4$ we have
$M(0)/2\ge1$. The choice $y=0$ and $r=1/2$ in \eqref{child} gives
\begin{equation}\label{inner}
 \int_{B_{1/2}}g\ge \kappa/2 .
\end{equation}

\subsection{Subdivision according to scaled energy}

For a ball $B=B_r(y)$ and $i>0$ let $iB=B_{ir}(y)$. Define
\[
 F_1(B)=r^\sigma\E(B),\qquad F_2(B)=r^\sigma\E(2B).
\]
Both quantities use the same scale $r$. Indeed, let $\E_{y,r}$ denote
the energy after the change of variables in \eqref{scaling} centered at
$y$ with scale $r$. Then
\[
 \E_{y,r}(B_i)=r^\sigma\E(y\delta_r B_i)
              =r^\sigma\E(B_{ir}(y))=F_i(B),\qquad i=1,2.
\]
In particular $F_1(B)\le F_2(B)$. In the construction below the balls
selected from a given $B$ can lie outside $B$. The containment
required for iteration concerns their fourfold enlargements.

\begin{lemma}\label{branch}
Let $0<\theta<1$. There are an integer $J_0$, a number
$\lambda=1/(100J_0)$, and constants $A_0>0$, $b_\lambda>0$
such that $J_0\lambda^\theta>1$ and the following assertion holds.
If $F_2(B)>A_0$, there are $J_0$ balls $B'$ of radius $\lambda r$
such that the balls $4B'$ are disjoint, contained in $4B$, and
\begin{equation}\label{childF}
 F_1(B')\ge b_\lambda F_2(B).
\end{equation}
\end{lemma}
\begin{proof}
\leavevmode\pdfbookmark[3]{Selection of disjoint enlarged balls}{proof-branch}%
\emph{Step 1. Choice of scales.}
Fix $0<\theta<1$. Choose an integer
$J_0>100^{\theta/(1-\theta)}$ and set $\lambda=1/(100J_0)$. Then
\[
 J_0\lambda^\theta
  =100^{-\theta}J_0^{1-\theta}>1,\qquad 0<\lambda\le 1/100.
\]
For the proof of the lemma work in the coordinates of $B=B_r(y)$
and write $\E'=\E_{y,r}$. Let $C_{\mathrm a}\ge1$ and $N$ be the
constants in \eqref{ordinary}. They are unchanged in these coordinates.
Define
\[
 A_0=2C_{\mathrm a}\lambda^{-N},\qquad
 s_i=2+\frac{i-1/2}{J_0},\qquad 1\le i\le J_0 .
\]
The smallest and largest radii satisfy
$s_1=2+50\lambda$ and $s_{J_0}=3-50\lambda$. Consequently
\[
 s_i-\lambda\ge 2+49\lambda>2,\qquad
 s_i+\lambda\le 3-49\lambda<3,\qquad 4\lambda<s_i\le4.
\]
For every $i$ the hypotheses of \eqref{ordinary} hold with $w=\lambda$.
Using $\E'(B_2)=F_2(B)$, we have
\begin{align*}
 F_2(B)
 &\le \E'(B_{s_i-\lambda})\\
 &\le C_{\mathrm a}\lambda^{-2}\E'(S_\lambda(s_i))
                 +C_{\mathrm a}\lambda^{-N}.
\end{align*}
The assumption $F_2(B)>A_0$ gives
$C_{\mathrm a}\lambda^{-N}<F_2(B)/2$. Subtracting the error and
multiplying by $\lambda^2/C_{\mathrm a}$ gives, for every $i$,
\[
 \E'(S_\lambda(s_i))\ge
          \frac{\lambda^2}{2C_{\mathrm a}}F_2(B).
\]

\proofstep{Step 2. One ball from each annulus}
Fix $i$. Choose points of $S_\lambda(s_i)$ successively, adding a
point whenever its distance from each point already chosen is at
least $\lambda$. For any $k$ points so chosen, the open balls of
radius $\lambda/2$ about them are disjoint. All these balls belong
to $B_4$ since their centers lie in $B_3$ and $\lambda/2<1$.
The volume formula gives
\[
 k\,|B_1|(\lambda/2)^Q\le |B_4|=4^Q|B_1|,
 \qquad k\le 8^Q\lambda^{-Q}.
\]
Thus the procedure terminates after finitely many steps. Denote the
chosen points by $x_{i,1},\ldots,x_{i,k_i}$. If an annular point lay
outside all the open balls $B_\lambda(x_{i,l})$, its distance to
each center would be at least $\lambda$, so one more point could
be chosen. Hence these balls cover the annulus. Positivity of the
energy density implies
\[
 \E'(S_\lambda(s_i))\le
 \sum_{l=1}^{k_i}\E'(B_\lambda(x_{i,l}))
 \le k_i\max_{1\le l\le k_i}\E'(B_\lambda(x_{i,l})).
\]
Choosing a maximizing center $x_i$, we obtain
\[
 \E'(B_\lambda(x_i))
 \ge \frac{\E'(S_\lambda(s_i))}{k_i}
 \ge \frac{\lambda^{Q+2}}{2C_{\mathrm a}8^Q}F_2(B).
\]
In the original coordinates of the lemma put
$B'_i=B_{\lambda r}(y\delta_r x_i)$. Since
$B'_i=y\delta_r B_\lambda(x_i)$, the scaling of $\E$ gives
\begin{align*}
 F_1(B'_i)
 &= (\lambda r)^\sigma \E(y\delta_r B_\lambda(x_i))\\
 &= \lambda^\sigma \E'(B_\lambda(x_i))
 \ge \frac{\lambda^{Q+2+\sigma}}{2C_{\mathrm a}8^Q}F_2(B).
\end{align*}
We can therefore take $b_\lambda=\lambda^{Q+2+\sigma}/(2C_{\mathrm a}8^Q)$.

\proofstep{Step 3. Separation and containment}
For $i\ne l$, the reverse triangle inequality gives
\begin{align*}
 r(x_i,x_l)
 &\ge |\rho(x_i)-\rho(x_l)|\\
 &\ge |s_i-s_l|-|\rho(x_i)-s_i|-|\rho(x_l)-s_l|\\
 &>1/J_0-2\lambda=98\lambda.
\end{align*}
This exceeds $8\lambda$, the sum of the radii of two fourfold
enlargements. For $x\in B_{4\lambda}(x_i)$ one also has
$\rho(x)<\rho(x_i)+4\lambda<3+4\lambda<4$.
The map $x\mapsto y\delta_r x$ takes $B_{4\lambda}(x_i)$ to
$4B'_i$ and $B_4$ to $4B$, preserving both disjointness and
containment. This proves all the assertions.
\end{proof}

\begin{proposition}\label{growth}
For every fixed $P_0>0$ the normalized solutions satisfy
\begin{equation}\label{fast}
 \kappa^{P_0}\E(B_{1/2})\longrightarrow\infty
 \qquad\text{as }\kappa\downarrow0 .
\end{equation}
\end{proposition}
\begin{proof}
\leavevmode\pdfbookmark[3]{Growth faster than every inverse power}{proof-growth}%
\emph{Step 1. Fix the constants and start the subdivision.}
Given $P_0>0$, choose $\theta$ with $0<\theta<1$ so close to one
that $\sigma/(1-\theta)>P_0$. For example, one can take
\[
 1-\theta=\min\{1/2,\sigma/(2P_0)\}.
\]
Take $J_0,\lambda,A_0,b_\lambda$ from Lemma~\ref{branch} with this
$\theta$. These constants are fixed as $\kappa$ tends to zero.
Write $c_{\mathrm e}>0$ for the lower bound constant in
\eqref{highenergy} and $c_{\mathrm p}>0$ for the constant in the
inequality $M(0)\ge c_{\mathrm p}/\kappa$ of \eqref{parent}.

Set $B^{(0)}=B_{1/16}$. For $\kappa\le c_{\mathrm p}/8$ we have
$1/M(0)\le1/8$. Applying \eqref{highenergy} at the origin with
$H=M(0)$ gives
\begin{align*}
 F_2(B^{(0)})
 &=16^{-\sigma}\E(B_{1/8})\\
 &\ge16^{-\sigma}\E(B_{1/M(0)})
 \ge16^{-\sigma} c_{\mathrm e}M(0)^\sigma
 \ge c_{\mathrm e}\left(\frac{c_{\mathrm p}}{16\kappa}\right)^\sigma .
\end{align*}
Since $\sigma>0$, this exceeds $A_0$ for every sufficiently small
$\kappa$. We henceforth consider only these values of $\kappa$.

Start with $B^{(0)}$ at generation zero. If a ball $B$ has
$F_2(B)>A_0$, replace it by the $J_0$ balls in Lemma~\ref{branch},
called its children. If $F_2(B)\le A_0$, declare $B$ terminal and
leave it unchanged. The root is subdivided at least once. Every ball
created in generation $k$ has radius $16^{-1}\lambda^k$ and
satisfies
\[
 4B\subset 4B^{(0)}=B_{1/4}.
\]
Indeed the radius of each child is $\lambda$ times the radius of its
parent and its fourfold enlargement lies in that of its parent. Both
claims follow by induction on $k$.

\proofstep{Step 2. Prove termination and disjointness}
For the fixed normalized solution let
$H_*=\sup_{B_{1/4}}M$. This is finite since $M$ is continuous on
$\overline B_{1/4}$. By definition of $M$ and \eqref{powers},
\[
 u^{q+1}=(u^{1/\alpha})^{Q+\sigma}\le M^{Q+\sigma},
 \qquad
 v^{p+1}=(v^{1/\beta})^{Q+\sigma}\le M^{Q+\sigma}.
\]
For every ball of radius $r$ in the construction, $2B\subset B_{1/4}$.
It follows that
\begin{align*}
 F_2(B)
 &=r^\sigma\int_{2B}\left(u^{q+1}+v^{p+1}\right)
 \le 2r^\sigma |2B| H_*^{Q+\sigma}\\
 &=2^{Q+1}|B_1|(rH_*)^{Q+\sigma}
 =C_{\mathrm v}(rH_*)^{Q+\sigma},
 \qquad C_{\mathrm v}=2^{Q+1}|B_1|.
\end{align*}
As $k\to\infty$ we have
$C_{\mathrm v}(16^{-1}\lambda^k H_*)^{Q+\sigma}\to0$.
Choose a finite $k_*$ for which this expression is at most $A_0$.
Every ball reaching generation $k_*$ must therefore be terminal.
The number of balls created is at most $\sum_{k=0}^{k_*}J_0^k$.
The bound $k_*$ may depend on the solution.

Denote by $\Tset$ the finite family of terminal balls. Two distinct
terminal balls cannot be ancestors of one another, since a terminal
ball has no children. Follow the two chains from the root until they
choose distinct children of the same parent. The fourfold enlargements
of those children are disjoint by Lemma~\ref{branch}. Every later
fourfold enlargement in each chain is contained in the corresponding
one of those two enlargements. Hence the balls in $\Tset$ are pairwise
disjoint, even when they belong to different generations.

\proofstep{Step 3. Bound the source integral on each terminal ball}
Write $B=B_r(y)\in\Tset$ and denote its immediate parent by $B^-$.
This parent exists since the root was subdivided. Because $B^-$ was
subdivided, $F_2(B^-)>A_0$. Thus
$F_1(B)\ge b_\lambda F_2(B^-)>b_\lambda A_0$ by \eqref{childF}.
Also $F_2(B)\le A_0$ by the rule for stopping. In particular
\begin{equation}\label{stop}
 b_\lambda A_0\le F_1(B)\le F_2(B)\le A_0.
\end{equation}
To convert these energy bounds into a source mass bound, define
\[
 \widetilde u(x)=r^\alpha u(y\delta_r x),\qquad
 \widetilde v(x)=r^\beta v(y\delta_r x).
\]
Use tildes for all quantities associated with this solution.
Equation \eqref{scaling} gives
\[
 \widetilde{\E}(B_1)=F_1(B),\qquad
 \widetilde{\E}(B_2)=F_2(B),\qquad
 \int_{B_1}\widetilde g=r^{-1}\int_B g .
\]
For $x\in B_1$ with $\widetilde M(x)\ge1$, each point $\eta$ of
$B_{1/\widetilde M(x)}(x)$ has
$\rho(\eta)<\rho(x)+1/\widetilde M(x)<2$. Hence
\[
 c_{\mathrm e}\widetilde M(x)^\sigma
 \le\widetilde{\E}(B_{1/\widetilde M(x)}(x))
 \le\widetilde{\E}(B_2)\le A_0 .
\]
Taking the power $1/\sigma$ and including the points at which
$\widetilde M(x)<1$ yields
\[
 \sup_{B_1}\widetilde M\le
 D_0:=\max\{1,(A_0/c_{\mathrm e})^{1/\sigma}\}.
\]
Consequently $\widetilde u\le D_0^\alpha$ and
$\widetilde v\le D_0^\beta$ on $B_1$. With
$D_1=\max\{D_0^\alpha,D_0^\beta\}$ we have
\[
 \widetilde{\en}
 =\widetilde u\,\widetilde f+\widetilde v\,\widetilde g
 \le D_1(\widetilde f+\widetilde g).
\]
After integration and use of \eqref{stop}, this shows that
\[
 \int_{B_1}\widetilde f+\int_{B_1}\widetilde g
 \ge D_1^{-1}\widetilde{\E}(B_1)
 \ge D_1^{-1} b_\lambda A_0.
\]
Set $\nu=b_\lambda A_0/(2D_1)>0$. If
$\int_{B_1}\widetilde g\ge\nu$, we already have a lower bound for
the desired integral. Otherwise $\int_{B_1}\widetilde f\ge\nu$.
For $x,\eta\in B_1$ with $x\ne\eta$, one has
$r(x,\eta)\le\rho(x)+\rho(\eta)<2$, so
$K(x,\eta)\ge c_n2^{-m}$. The second equality in \eqref{pot} gives
\[
 \widetilde v(x)\ge
 \int_{B_1}K(x,\eta)\widetilde f(\eta)\dd\eta
 \ge c_n2^{-m}\nu\qquad(x\in B_1).
\]
It follows in this case that
$\int_{B_1}\widetilde g=\int_{B_1}\widetilde v^p
\ge |B_1|(c_n2^{-m}\nu)^p$. In either case take
$c_\lambda=\min\{\nu,|B_1|(c_n2^{-m}\nu)^p\}>0$.
Multiplication by $r$ gives
\begin{equation}\label{stopmass}
 \int_B g\ge c_\lambda r .
\end{equation}
This estimate holds on every terminal ball with the same constant.
In particular, no membership of its center in $\reg$ is needed.

\proofstep{Step 4. Sum over the terminal balls}
Let $r_B$ denote the radius of a ball $B\in\Tset$.
By Step 2 and \eqref{stop},
\[
 b_\lambda A_0\le F_2(B)\le C_{\mathrm v}(r_B H_*)^{Q+\sigma},
 \qquad
 r_B\ge\frac{a_\lambda}{H_*},\qquad
 a_\lambda=\left(\frac{b_\lambda A_0}{C_{\mathrm v}}\right)^{1/(Q+\sigma)}.
\]
At any stage of the construction consider the sum of the
$\theta$-powers of the radii of the current balls, including those
already declared terminal. Replacing one ball of radius $r$ changes
this sum by
\[
 -r^\theta+J_0(\lambda r)^\theta
  =(J_0\lambda^\theta-1)r^\theta>0.
\]
Initially the sum is $16^{-\theta}$. After the last subdivision it
is $\sum_{B\in\Tset}r_B^\theta$, so
\[
 \sum_{B\in\Tset}r_B^\theta\ge16^{-\theta}.
\]
Since $1-\theta>0$, the radius lower bound implies
\[
 r_B=r_B^\theta r_B^{1-\theta}
 \ge r_B^\theta a_\lambda^{1-\theta} H_*^{-(1-\theta)} .
\]
All the terminal balls are disjoint and contained in $B_{1/4}$.
Thus \eqref{parent} and \eqref{stopmass} give
\begin{align*}
 2\kappa
 &\ge (1+\eps)\kappa
 \ge \int_{B_1}g
 \ge \sum_{B\in\Tset}\int_B g
 \ge c_\lambda\sum_{B\in\Tset}r_B\\
 &\ge c_\lambda a_\lambda^{1-\theta}H_*^{-(1-\theta)}
                 \sum_{B\in\Tset}r_B^\theta
 \ge c_\lambda a_\lambda^{1-\theta}16^{-\theta}
                 H_*^{-(1-\theta)} .
\end{align*}
Multiplying by $H_*^{1-\theta}/(2\kappa)$, then taking the
positive power $1/(1-\theta)$, yields
\[
 H_*\ge D_\theta \kappa^{-1/(1-\theta)},\qquad
 D_\theta=\left(\frac{c_\lambda a_\lambda^{1-\theta}16^{-\theta}}{2}
          \right)^{1/(1-\theta)}>0 .
\]

\proofstep{Step 5. Return to the energy in the inner half of the parent ball}
For small enough $\kappa$ we have $H_*\ge8$. Choose $x_*\in B_{1/4}$
such that $M(x_*)\ge H_*/2$, which is possible by the definition of
the supremum. Since $2/H_*\le1/4$, the triangle inequality gives
$B_{2/H_*}(x_*)\subset B_{1/2}$. Applying \eqref{highenergy} with
$H=H_*/2$, we obtain
\begin{align*}
 \kappa^{P_0}\E(B_{1/2})
 &\ge \kappa^{P_0}\E(B_{2/H_*}(x_*))
 \ge c_{\mathrm e}\kappa^{P_0}(H_*/2)^\sigma\\
 &\ge c_{\mathrm e}2^{-\sigma}D_\theta^\sigma
           \kappa^{P_0-\sigma/(1-\theta)} .
\end{align*}
The last exponent is strictly negative by the initial choice of
$\theta$. The factor preceding this power is positive and independent
of $\kappa$. The right hand side therefore tends to infinity, proving
\eqref{fast}.
\end{proof}

\section{Two disjoint balls in a thin annulus}\label{sec:packing}

We keep $d=1$, the normalized solutions of Section~\ref{sec:tree} and
$\eps=\kappa^{pq}$. Every limit in this section is along the sequence
in \eqref{parent} as $\kappa\downarrow0$. We explain the accuracy needed
in the selection. By \eqref{inner}, the inner half of $B_1$ already
accounts for at least $\kappa/2$ of its $g$-mass. If the disjoint
admissible balls outside $B_{1/2}$ have radii summing to $S$, then
\eqref{child} gives a further mass of at least $\kappa S$. The amount
left under the upper bound in \eqref{parent} is therefore at most
\[
 (1+\eps)\kappa-\kappa/2-\kappa S
   =\kappa\big(\eps+1/2-S\big).
\]
We want this to be at most a fixed multiple of $\eps\kappa$ while
the complement of the balls retains positive volume. To this end
we make $1/2-S=O(\eps)$. Each interval of radii of width $2\delta$
will supply two balls of radius close to $\delta$.

\subsection{Intervals of comparable energy}
For the normalized solution under consideration put
\[
 F(s)=\E(B_s),\qquad j_0=\lfloor\log_2 F(1/2)\rfloor,\qquad
 j_1=\lfloor\log_2 F(1)\rfloor .
\]
Both integers are finite for each solution because the energy density
is continuous and strictly positive on $\overline B_1$. In fact, for
$1/2\le a<b\le1$, if $e_-=\min_{\overline B_1}\en$ and
$e_+=\max_{\overline B_1}\en$, then
\[
 0<e_- |B_1|(b^Q-a^Q)
 \le F(b)-F(a)
 =\int_{B_b\setminus B_a}\en
 \le e_+ |B_1|(b^Q-a^Q).
\]
This proves strict increase and continuity. We need no bound on
$e_\pm$ uniform in the sequence.

Fix $N$ from Proposition~\ref{shell} and $0<\zeta<1/(2N)$,
independently of the solution. For $j\ge j_0$ define
\begin{equation}\label{dyadic}
 I_j=\{s\in[1/2,1]:2^j\le F(s)<2^{j+1}\},\qquad
 \delta_j=2^{-\zeta j},\qquad w_j=\eps\delta_j .
\end{equation}
Every $s\in[1/2,1]$ belongs to exactly one $I_j$, namely the one
with $j=\lfloor\log_2 F(s)\rfloor$. By monotonicity each nonempty
$I_j$ is an interval, possibly a singleton at the right endpoint.
For $j>j_1$ the interval is empty. Hence
$\sum_{j=j_0}^{j_1}|I_j|=1-1/2=1/2$. Although $j_1-j_0$ need
not be bounded along the sequence, our error estimate will be
independent of this difference.

\subsubsection*{Control of the largest spatial scale}
By \eqref{fast}, $F(1/2)\to\infty$, so $j_0\to\infty$.
Since $\zeta>0$, the numbers $\delta_j$ decrease with $j$.
The relation $2^{j_0}\le F(1/2)<2^{j_0+1}$ gives
$\delta_{j_0}<2^\zeta F(1/2)^{-\zeta}$. For any prescribed $K_0>0$,
choose $P_0=K_0/\zeta$ in Proposition~\ref{growth}. Then
\[
 0\le\frac{\delta_{j_0}}{\kappa^{K_0}}
 \le 2^\zeta\big(\kappa^{K_0/\zeta}F(1/2)\big)^{-\zeta}
 \longrightarrow0 .
\]
We have proved that, for every $K_0>0$,
\begin{equation}\label{smallest}
 \delta_{j_0}=o(\kappa^{K_0}).
\end{equation}

\subsubsection*{Uniform control of the additive error}
Let $C\ge1$ be a common constant in \eqref{twoball}. Set
$\nu=1-\zeta N>1/2$. For all $j\ge j_0$,
\begin{align*}
 \frac{Cw_j^{-N}}{2^j}
 &=C\eps^{-N}2^{-(1-\zeta N)j}
   \le C\kappa^{-pqN}2^{-\nu j_0}\\
 &=C\kappa^{-pqN}\delta_{j_0}^{\nu/\zeta}
   =C\left(\frac{\delta_{j_0}}{\kappa^{pqN\zeta/\nu}}\right)^{\nu/\zeta}
   \longrightarrow0.
\end{align*}
Here the last limit is \eqref{smallest} with $K_0=pqN\zeta/\nu>0$.
We can thus take $\kappa$ small enough that $0<\eps<1/8$,
$\delta_{j_0}<1/8$ and the last upper bound is at most $1/4$.
For this single choice, simultaneously for all $j\ge j_0$,
\begin{equation}\label{absorb}
 4\delta_j<1/2,\qquad
 Cw_j^{-N}=C\eps^{-N}2^{\zeta Nj}\le 2^{j-2}.
\end{equation}
In particular $0<w_j<\delta_j<1/4$ and
$4\delta_j<s\le4$ for every $s\in[1/2,1]$. These are all the
restrictions on $s,w_j,\delta_j$ in Proposition~\ref{shell}.

\begin{lemma}\label{goodlength}
For every nonempty $I_j$ one can select a finite, possibly empty,
family of pairwise disjoint open subintervals
$(s-\delta_j,s+\delta_j)$ of $I_j$ with the following property.
Each $S_{w_j}(s)$ contains two points satisfying \eqref{separation}
with $w=w_j$ and $\delta=\delta_j$. The sum of the lengths of the
selected intervals over all $j$ equals $1/2-L_\kappa$, where
$L_\kappa\ge0$ and $L_\kappa=o(\eps)$.
\end{lemma}

\begin{proof}
\leavevmode\pdfbookmark[3]{Total length of discarded intervals}{proof-goodlength}%
\emph{Step 1. Divide each energy interval into pieces.}
For $I_j\ne\varnothing$ put $a_j=\inf I_j$, $b_j=\sup I_j$,
$\ell_j=b_j-a_j$ and $k_j=\lfloor\ell_j/(2\delta_j)\rfloor$.
For $1\le l\le k_j$ take
\[
 s_{j,l}=a_j+(2l-1)\delta_j,\qquad
 D_{j,l}=(s_{j,l}-\delta_j,s_{j,l}+\delta_j)
       =(a_j+2(l-1)\delta_j,a_j+2l\delta_j).
\]
The inequality $2k_j\delta_j\le\ell_j$ guarantees containment
in $I_j$, whether its endpoints are included or excluded. The
intervals are open and pairwise disjoint. The uncovered length is
$\ell_j-2k_j\delta_j\in[0,2\delta_j)$, since the omitted endpoints
have length zero. For $k_j=0$ no interval is taken, and this same
bound covers the entire remainder.

\proofstep{Step 2. Quantify the energy increase for a discarded interval}
Keep $D_{j,l}$ if there are $\xi_1,\xi_2\in S_{w_j}(s_{j,l})$
such that both $M(\xi_i)>w_j^{-2}$ and $r(\xi_1,\xi_2)>3\delta_j$.
Otherwise discard it. For a discarded interval let $s=s_{j,l}$
and put $s^-=s-w_j$, $s^+=s+w_j$.
Since $w_j<\delta_j$, both belong to $D_{j,l}\subset I_j$.
In particular $F(s^-)\ge 2^j$ and $F(s^+)<2^{j+1}$.
The spheres $\rho=s^\pm$ have measure zero, so
$\E(S_{w_j}(s))=F(s^+)-F(s^-)$. The absence of the required pair
allows us to apply \eqref{twoball}. By \eqref{absorb},
\begin{align*}
 2^j
 &\le F(s^-)
 \le C(\delta_j/w_j)^2\big(F(s^+)-F(s^-)\big)+Cw_j^{-N}\\
 &\le C\eps^{-2}\big(F(s^+)-F(s^-)\big)+2^{j-2}.
\end{align*}
Subtracting $2^{j-2}$ and multiplying by $\eps^2/C$, we obtain
\[
 F(s^+)-F(s^-)\ge
 \frac{\eps^2}{C}(2^j-2^{j-2})
 =\frac{3}{4C}\eps^2 2^j .
\]
The factor $3/(4C)$ is independent of $j$ and of the solution.

\proofstep{Step 3. Count the discarded intervals}
Let $n_j$ be their number. When $n_j>0$, order the corresponding
central intervals as $(a'_i,b'_i)$, $1\le i\le n_j$, so that
$b'_i\le a'_{i+1}$. All endpoints lie in $I_j$. Monotonicity gives
\begin{align*}
 \sum_{i=1}^{n_j}(F(b'_i)-F(a'_i))
 &= F(b'_{n_j})-F(a'_1)
    -\sum_{i=1}^{n_j-1}\big(F(a'_{i+1})-F(b'_i)\big)\\
 &\le F(b'_{n_j})-F(a'_1)
 \le 2^{j+1}-2^j=2^j .
\end{align*}
The lower bound from Step 2 now gives
$n_j(3/(4C))\eps^2 2^j\le 2^j$, or $n_j\le(4C/3)\eps^{-2}$.
The same bound holds if $n_j=0$.

\proofstep{Step 4. Sum the lengths over all energy intervals}
In $I_j$ the discarded pieces have total length $2n_j\delta_j$,
and the initial subdivision left an additional length smaller than
$2\delta_j$. Let $L_\kappa$ be the sum of both losses over all the
nonempty $I_j$. Since $\delta_{j_0+i}=\delta_{j_0}2^{-\zeta i}$,
\[
 \sum_{j\ge j_0}\delta_j
 =\delta_{j_0}\sum_{i=0}^\infty 2^{-\zeta i}
 =\frac{\delta_{j_0}}{1-2^{-\zeta}}.
\]
Thus, increasing the constant if needed,
\begin{equation}\label{lost}
 0\le L_\kappa\le C(1+\eps^{-2})\sum_{j\ge j_0}\delta_j
 \le C_\zeta(1+\eps^{-2})\delta_{j_0}=o(\eps).
\end{equation}
For the last equality, division by $\eps$ bounds the quotient by
$C_\zeta(\eps^{-1}+\eps^{-3})\delta_{j_0}
\le 2C_\zeta\delta_{j_0}/\kappa^{3pq}$ because $0<\eps<1$.
This tends to zero by \eqref{smallest} with $K_0=3pq$.
The original length was $1/2$, so the retained length is precisely
$1/2-L_\kappa$.
\end{proof}

\subsection{Recovery of the radial length}

\begin{proposition}\label{packing}
There is a finite family $\mathcal B$ of pairwise disjoint balls
in $B_1\setminus\overline B_{1/2}$ such that, writing $r_B$ for
the radius of $B$,
\begin{align}
 &\int_B g\ge \kappa r_B\quad(B\in\mathcal B), \label{eachball}\\
 &\sum_{B\in\mathcal B}r_B=(1-3\eps)(1/2-L_\kappa)\le1/2,\qquad
       \sum_{B\in\mathcal B}|B|=o(1). \label{sumrad}
\end{align}
Here $L_\kappa$ is the nonnegative loss in \eqref{lost}.
\end{proposition}

\begin{proof}
\leavevmode\pdfbookmark[3]{Two balls in each retained annulus}{proof-packing}%
\emph{Step 1. Move the two points to admissible centers.}
Fix one interval $(s-\delta_j,s+\delta_j)$ kept in
Lemma~\ref{goodlength}. Abbreviate $\delta=\delta_j$,
$w=w_j=\eps\delta$. We have
\[
 |\rho(\xi_i)-s|<w,\qquad M(\xi_i)>w^{-2}\quad(i=1,2),
 \qquad r(\xi_1,\xi_2)>3\delta.
\]
The inequalities $M(\xi_i)>w^{-2}$ alone do not guarantee membership
in $\reg$. Apply Lemma~\ref{high} separately to $\xi_1$ and $\xi_2$.
It gives $y_1,y_2\in\reg$ with
\[
 r(y_i,\xi_i)<\frac2{M(\xi_i)}<2w^2,\qquad
 M(y_i)\ge M(\xi_i)>w^{-2}.
\]
The reverse triangle inequality implies
$|\rho(y_i)-s|\le r(y_i,\xi_i)+|\rho(\xi_i)-s|<w+2w^2$.

\proofstep{Step 2. Fit both balls into the assigned annulus}
Set $r_*=(1-3\eps)\delta=\delta-3w>0$ and take $B_{r_*}(y_i)$
for $i=1,2$. For $\xi$ in either ball the previous inequalities give
\begin{align*}
 |\rho(\xi)-s|
 &\le|\rho(\xi)-\rho(y_i)|+|\rho(y_i)-s|\\
 &< r_*+w+2w^2=\delta-2w+2w^2
 =\delta-2w(1-w)<\delta .
\end{align*}
We used $0<w<1$. Since $1/2\le s-\delta$ and $s+\delta\le1$,
each ball lies strictly outside $\overline B_{1/2}$ and inside $B_1$.
In particular the same computation at the upper endpoint gives
\[
 \rho(y_i)+r_*<s+w+2w^2+r_*<s+\delta\le1 .
\]
This proves the numerical containment condition required in
\eqref{child}.

\proofstep{Step 3. Verify disjointness}
Using both displacement bounds and the initial separation,
\[
 r(y_1,y_2)\ge r(\xi_1,\xi_2)-r(y_1,\xi_1)-r(y_2,\xi_2)
 >3\delta-4w^2 .
\]
The difference between this last lower bound and $2r_*$ is
\[
 3\delta-4w^2-2(1-3\eps)\delta
 =\delta+6w-4w^2=\delta+2w(3-2w)>0 .
\]
If the balls shared a point, the triangle inequality through that
point would give $r(y_1,y_2)<2r_*$. Thus the two balls are disjoint.
For distinct retained intervals, Step 2 puts the balls in the inverse
images under $\rho$ of disjoint open intervals. These inverse images
are disjoint even when the closures of the intervals meet.

\proofstep{Step 4. Obtain the mass lower bound with coefficient one}
Since $0<\eps<1/8$ and $\delta<1/8$, we have
$1-3\eps>5/8$ and $\eps^2\delta<1/512$. It follows that
\[
 r_*M(y_i)>(1-3\eps)\delta w^{-2}
 =\frac{1-3\eps}{\eps^2\delta}>1 .
\]
Thus $y_i\in\reg$, $r_*M(y_i)\ge1$, and $\rho(y_i)+r_*\le1$.
All three assumptions of \eqref{child} hold for the same normalized
solution and the same infimum $\kappa(L)$. Applying \eqref{child}
proves \eqref{eachball}.

\proofstep{Step 5. Compute the sum of radii and the occupied volume}
Take the two balls from each retained interval to form $\mathcal B$.
There are finitely many intervals for each fixed solution. Each interval
of length $2\delta$ contributes
$2r_*=2(1-3\eps)\delta$ to the sum of the radii. Thus, if
$\mathcal I$ denotes the family of retained intervals,
\[
 \sum_{B\in\mathcal B}r_B
 =(1-3\eps)\sum_{I\in\mathcal I}|I|
 =(1-3\eps)(1/2-L_\kappa)\le 1/2.
\]
Every radius is at most $\delta_{j_0}$. Since $Q>1$, we can
estimate the volume separately by
\begin{align*}
 0\le \sum_{B\in\mathcal B}|B|
 &= |B_1|\sum_{B\in\mathcal B} r_B^{Q-1}r_B\\
 &\le |B_1|\delta_{j_0}^{Q-1}\sum_{B\in\mathcal B}r_B
 \le \tfrac12 |B_1|\delta_{j_0}^{Q-1}
 \longrightarrow0 .
\end{align*}
The last limit follows from \eqref{smallest}. This proves both parts
of \eqref{sumrad}.
\end{proof}

\section{Proof of Theorem~\ref{main}}\label{sec:proof}

\begin{proof}
\leavevmode\pdfbookmark[2]{Final mass comparison and nonnegative solutions}{proof-main}%
\emph{Step 1. Reduce the statement to the endpoint.}
Suppose that $(u,v)$ is a positive classical entire solution with
$p,q>0$, $pq>1$ satisfying \eqref{sub} and \eqref{range}.
If $q>p$, put $(u',v')=(v,u)$ and $(p',q')=(q,p)$. Then
$-\LH u'=u^q=(v')^{p'}$ and $-\LH v'=v^p=(u')^{q'}$.
The left side of \eqref{sub} is unchanged. Formula \eqref{exps}
interchanges the two exponents $\alpha,\beta$, leaving their maximum
unchanged. We may therefore assume $p\ge q$. With the notation
\eqref{pars},
\[
 \alpha-\beta=\frac{2(p-q)}{pq-1}\ge0,\qquad
 \sigma=\alpha+\beta-(Q-2)>0 .
\]
In particular
\[
 \max\{\alpha,\beta\}\ge Q-3
 \ \Longleftrightarrow\ \alpha\ge (Q-2)-1
 \ \Longleftrightarrow\ d=Q-2-\alpha\le 1.
\]
Lemma~\ref{mass} excludes $d<0$ by the mass upper bound on large
balls and $d=0$ by the sum of the masses on disjoint dyadic annuli.
If $0<d<1$, Proposition~\ref{strict} gives a contradiction by
\eqref{many}, since $r^{d-1}\to\infty$ as $r\downarrow0$. If $d=1$,
the same proposition excludes $\kappa_\infty>0$. As
$\kappa_\infty\ge0$, it remains to exclude exactly the case
\[
 d=1,\qquad \kappa(L)\downarrow0 .
\]

\proofstep{Step 2. Record the estimates on a common sequence}
Take the parent balls of Section~\ref{sec:tree}, with
$\kappa=\kappa(L)$ and $\eps=\kappa^{pq}$. For each $L$ use the
normalized solution from that section. In particular,
\begin{align*}
 \int_{B_1}g &\le(1+\eps)\kappa &&\text{by \eqref{parent}},\\
 \int_{B_{1/2}}g &\ge\kappa/2 &&\text{by \eqref{inner}} .
\end{align*}
Proposition~\ref{growth} applies to this same sequence. Its estimate
\eqref{fast} implies \eqref{smallest} and \eqref{absorb}, so that
Lemma~\ref{goodlength} and Proposition~\ref{packing} furnish a
family $\mathcal B$ for each sufficiently large $L$. In particular
\begin{align*}
 \sum_{B\in\mathcal B}\int_B g
 &\ge\kappa\sum_{B\in\mathcal B}r_B
 =\kappa(1-3\eps)(1/2-L_\kappa),\\
 0\le L_\kappa&=o(\eps),\qquad
 \sum_{B\in\mathcal B}|B|\longrightarrow0.
\end{align*}
The mass estimates in this step share exactly the same $\kappa$.
This is why the unit coefficient in \eqref{child} was retained.

\proofstep{Step 3. Use both equations to obtain a pointwise lower bound}
Define $k_*=c_n2^{-m}>0$. For distinct $\xi,\eta\in B_1$,
$r(\xi,\eta)\le\rho(\xi)+\rho(\eta)<2$, hence
$K(\xi,\eta)=c_n r(\xi,\eta)^{-m}\ge k_*$. The diagonal can be
omitted from the integrals because it has measure zero. Positivity
permits us to restrict the first potential in \eqref{pot} to
$B_{1/2}$. Thus for every $\xi\in B_1$,
\begin{align*}
 u(\xi)&=\int_{\HH}K(\xi,\eta)g(\eta)\dd\eta\\
       &\ge\int_{B_{1/2}} K(\xi,\eta)g(\eta)\dd\eta
        \ge k_*\int_{B_{1/2}}g
        \ge (k_*/2)\kappa .
\end{align*}
This lower bound holds at every integration point of $B_1$ in the
second potential equation. Since $q>0$, raising it to the power
$q$ preserves the inequality. We obtain
\begin{align*}
 v(\xi)
 &=\int_{\HH} K(\xi,\eta)u(\eta)^q\dd\eta\\
 &\ge k_*\int_{B_1}u(\eta)^q\dd\eta
 \ge k_* |B_1|(k_*/2)^q\kappa^q .
\end{align*}
Set $c_v=k_* |B_1|(k_*/2)^q$ and $c_g=c_v^p$. Raising the last
bound to the positive power $p$ gives
\begin{equation}\label{background}
 v(\xi)\ge c_v\kappa^q,\qquad
 g(\xi)=v(\xi)^p\ge c_g\kappa^{pq}
 \qquad(\xi\in B_1).
\end{equation}
Both constants are positive and independent of $L$. The calculation
uses only monotonicity of the powers, so it covers $\min(p,q)\le1$.

\proofstep{Step 4. Estimate the mass of the remaining set}
Define
\[
 D_\kappa=B_1\setminus
 \left(B_{1/2}\cup\bigcup_{B\in\mathcal B}B\right).
\]
By Proposition~\ref{packing}, all the balls in $\mathcal B$ are
pairwise disjoint and lie in $B_1\setminus\overline B_{1/2}$.
Finite additivity and the volume formula therefore give
\begin{align*}
 |D_\kappa|
 &=|B_1|-|B_{1/2}|-\sum_{B\in\mathcal B}|B|\\
 &=|B_1|(1-2^{-Q})-\sum_{B\in\mathcal B}|B|.
\end{align*}
Put $V_*=\tfrac12|B_1|(1-2^{-Q})>0$. By \eqref{sumrad} the sum
in the last line is at most $V_*$ for all sufficiently large $L$.
Hence $|D_\kappa|\ge V_*$. Integrating \eqref{background} on
$D_\kappa$ yields
\[
 \int_{D_\kappa}g\ge c_g |D_\kappa|\kappa^{pq}
 \ge c_{\mathrm{rem}}\kappa^{pq},\qquad c_{\mathrm{rem}}=c_g V_*>0 .
\]
The use of \eqref{background} only on $D_\kappa$ ensures that this
contribution is disjoint from every integral in Step 2.

\proofstep{Step 5. Compare the two orders of the mass}
The parent ball is exactly the disjoint union of the inner ball,
the selected balls and $D_\kappa$. Consequently,
\begin{align*}
 (1+\eps)\kappa
 &\ge \int_{B_1}g\\
 &=\int_{B_{1/2}}g+\sum_{B\in\mathcal B}\int_B g
                    +\int_{D_\kappa}g\\
 &\ge \frac{\kappa}{2}
       +\kappa(1-3\eps)(1/2-L_\kappa)
       +c_{\mathrm{rem}}\kappa^{pq}.
\end{align*}
We retain the loss $L_\kappa$ until the last division. Expanding
the product and subtracting the first two terms gives
\begin{align*}
 c_{\mathrm{rem}}\kappa^{pq}
 &\le \kappa\left(1+\eps-\tfrac12
                  -(1-3\eps)(\tfrac12-L_\kappa)\right)\\
 &=\kappa\left(1+\eps-\tfrac12-\tfrac12
                  +\tfrac32\eps+(1-3\eps)L_\kappa\right)\\
 &=\kappa\left(\tfrac52\eps+(1-3\eps)L_\kappa\right).
\end{align*}
Since $\eps=\kappa^{pq}>0$, divide by $\eps$ to get
\[
 0<c_{\mathrm{rem}}\le\kappa\left(\frac52+
                     (1-3\eps)\frac{L_\kappa}{\eps}\right).
\]
By \eqref{lost} we have $L_\kappa/\eps\to0$. For example, once this
quotient is at most one and $0<\eps<1/8$, the right side is bounded
by $7\kappa/2$, which is less than $c_{\mathrm{rem}}$ for
$\kappa<2c_{\mathrm{rem}}/7$. This is impossible for all sufficiently large $L$.
The endpoint $d=1$ is excluded.

\proofstep{Step 6. Pass from positive to nonnegative solutions}
Let $u,v\ge0$ solve the two differential equations. The calculation
leading to \eqref{green} applies to $C^2$ functions with continuous
sources, so it applies also at a zero of either component. If
$u(\xi_0)=0$, then for every $R>0$ the two nonnegative terms in
\eqref{green} have sum zero. In particular
\[
 0=c_n\int_{B_R(\xi_0)}
       \big(\rho_{\xi_0}(\eta)^{-m}-R^{-m}\big)v(\eta)^p\dd\eta .
\]
The weight is strictly positive whenever
$0<\rho_{\xi_0}(\eta)<R$. If $v$ were positive at any such point,
continuity would give a small ball on which both factors have positive
lower bounds, contradicting the zero integral. Thus $v=0$ throughout
the punctured ball and at its center by continuity. Since $R$ is
arbitrary, $v\equiv0$ on $\HH$, and $u^q=-\LH v=0$ implies $u\equiv0$.
If $v(\xi_0)=0$, the Green formula for $v$ gives a zero integral of
the same weight against $u^q$, so $u\equiv0$ and then $v^p=-\LH u=0$.
This is the strong minimum principle in the present setting
\cite{bony}. A nonnegative pair different from $(0,0)$ would have to
be positive everywhere, which Steps 1--5 have ruled out.
\end{proof}

\begin{remark}
The reason for the restriction on the exponents can be seen from
the last mass comparison. For a general $d>0$, normalization at a
nearly minimizing ball gives a lower bound $\kappa r_B^d$ on an
admissible subball. At $d=1$ the inner ball and the two balls per
retained interval contribute at least
$\kappa[1/2+(1-3\eps)(1/2-L_\kappa)]$. The coefficient tends to one.
For $d>1$, even if the same geometric selection were available, the
sum arising from the small balls would satisfy
\[
 0\le\sum_{B\in\mathcal B} r_B^d
 =\sum_{B\in\mathcal B}r_B^{d-1}r_B
 \le\big(\max_{B\in\mathcal B}r_B\big)^{d-1}
      \sum_{B\in\mathcal B}r_B
 \le\tfrac12\delta_{j_0}^{d-1}\longrightarrow0 .
\]
The inner ball would contribute a guaranteed coefficient $2^{-d}<1$.
The additional lower bound of order $\kappa^{pq}$ in Step 4 divided
by $\kappa$ is of order $\kappa^{pq-1}\to0$. These lower estimates
would leave a fixed deficit in the comparison with the parent mass.
The argument therefore does not decide the part of the subcritical
region where $d>1$, equivalently $\max\{\alpha,\beta\}<Q-3$.
\end{remark}

\section*{Declarations}

\noindent\textbf{Funding}\enspace
Jialin Wang was supported by the Jiangxi Provincial Natural Science
Foundation (Grant No.~20242BAB26003). Shuijin Zhang was supported by
the Science and Technology Research Project of Jiangxi Provincial
Department of Education (Grant No.~GJJ2401103) and the Special Project
for the Training of Early-Career Young Scientific and Technological
Talents in Jiangxi Province (Grant No.~20252BEJ730255).

\smallskip
\noindent\textbf{Author Contribution}\enspace
Both authors contributed equally to the mathematical analysis,
calculations, and preparation of the manuscript.

\smallskip
\noindent\textbf{Conflict of Interest}\enspace
The authors declare that they have no conflict of interest between
each other.

\smallskip
\noindent\textbf{Data Availability Statement}\enspace
All of the data for the research is included in the manuscript.

\smallskip
\noindent\textbf{Declaration of AI Use}\enspace
Through joint discussions, the authors developed the research ideas,
the proof strategy, and the overall framework of this study.
The authors used artificial intelligence (AI) to assist in deriving
some of the formulas. They take full responsibility for the entire
content of the manuscript.

\end{document}